\documentclass[11pt,a4paper,reqno]{amsart}
\usepackage[T1]{fontenc}
\usepackage{lmodern}
\usepackage{amssymb,esint,needspace,booktabs}
\usepackage[width=164mm,height=250mm,centering,headheight=14pt,headsep=7mm]{geometry}
\usepackage[expansion=false]{microtype}
\usepackage{xcolor,ragged2e}
\definecolor{link}{RGB}{22,57,91}
\usepackage[colorlinks,allcolors=link,bookmarksnumbered=true,
  pdfauthor={Da Liu and Shujun Shi},
  pdftitle={Sharp Liouville theorems for the fractional Lane--Emden equation with a gradient term},
  pdfsubject={Entire solutions and sharp supersolution criteria on the scaling curve},
  pdfkeywords={fractional Laplacian, Lane-Emden equation, viscosity solution, moving spheres, critical exponent}]{hyperref}
\usepackage{bookmark}
\allowdisplaybreaks[1]
\newcommand{\proofstep}[2]{\par\medskip\noindent\textbf{Step~#1.} \emph{#2.}\enspace\ignorespaces}
\AtBeginDocument{\lefthyphenmin=3\righthyphenmin=3\hyphenpenalty=300}
\numberwithin{equation}{section}
\newtheorem{theorem}{Theorem}[section]
\newtheorem{lemma}[theorem]{Lemma}
\newtheorem{prop}[theorem]{Proposition}
\newtheorem{cor}[theorem]{Corollary}
\theoremstyle{definition}
\newtheorem{definition}[theorem]{Definition}
\theoremstyle{remark}
\newtheorem{remark}[theorem]{Remark}
\newcommand{\R}{\mathbb R}
\newcommand{\Sph}{\mathbb S}
\newcommand{\eps}{\varepsilon}
\newcommand{\la}{\lambda}
\newcommand{\al}{\alpha}
\newcommand{\Nor}[1]{\|#1\|_0}
\newcommand{\Y}[1]{\|#1\|_Y}
\newcommand{\X}[1]{\|#1\|_X}
\newcommand{\pv}{\operatorname{PV}}
\newcommand{\cn}{c_{n,s}}
\newcommand{\loc}{\mathrm{loc}}
\newcommand{\arsinh}{\operatorname{arsinh}}
\newcommand{\dref}[1]{\href{https://doi.org/#1}{doi:\nolinkurl{#1}}}

\newcommand{\preprint}[1]{\href{https://arxiv.org/abs/#1}{\mbox{arXiv:#1}}}
\newcommand{\cpow}{\mathcal C}
\title[Sharp Liouville theorems for the fractional Lane--Emden equation]{Sharp Liouville theorems for the fractional\\ Lane--Emden equation with a gradient term}

\author{Da Liu}
\address[Da Liu]{School of Mathematical Sciences, Harbin Normal University,\newline Harbin 150025, Heilongjiang Province, China}
\email{\href{mailto:2024400034@stu.hrbnu.edu.cn}{2024400034@stu.hrbnu.edu.cn}}

\author{Shujun Shi}
\address[Shujun Shi, corresponding author]{School of Mathematical Sciences, Harbin Normal University,\newline Harbin 150025, Heilongjiang Province, China}
\email{\href{mailto:shjshi@hrbnu.edu.cn}{shjshi@hrbnu.edu.cn}}

\makeatletter
\@namedef{subjclassname@2020}{%
	\textup{2020} Mathematics Subject Classification}
\makeatother

\begin{document}
\begin{abstract}
Let $n\ge2$, $0<s<1$, and $p_S=(n+2s)/(n-2s)$.
We study nonnegative viscosity solutions of
\begin{equation*}
(-\Delta)^s u=u^p+M|Du|^q\quad\text{in }\mathbb R^n,
\end{equation*}
where $p>1$ and $q>0$. For each $M>0$, we prove that
the equation has only the zero solution for every $1<p\le p_S$
if and only if $q\le p_S$. For $q>p_S$, we construct positive
radial solutions for $p_S-\delta_0<p<p_S$, with $\delta_0>0$
independent of $M>0$.
On the scaling curve $q=2sp/(p-1+2s)$, we establish
nonexistence results for positive solutions with coefficients of either sign.
We also determine the sharp range of $M\in\R$ for the existence
of positive supersolutions and characterize all possible values of
$\liminf_{|x|\to\infty}|x|^{2s/(p-1)}u(x)$.
Each such value is attained as a limit by a smooth, bounded,
radial strict supersolution.
\end{abstract}
\maketitle
\markboth{Da Liu and Shujun Shi}{Sharp Liouville theorems for the fractional Lane--Emden equation}

\section{Introduction}\label{intro}

Let $n\ge2$, $0<s<1$, $p>1$, and $q>0$. We study the equation
\begin{equation}\label{eq}
 (-\Delta)^s u=u^p+M|Du|^q\quad\text{in }\mathbb R^n,\qquad u\ge0,
\end{equation}
and the associated inequality
\begin{equation}\label{ineq}
 (-\Delta)^s u\ge u^p+M|Du|^q\quad\text{in }\R^n,\qquad u\ge0 .
\end{equation}
Here $D$ denotes the Euclidean gradient. We allow $M\in\R$ on the
scaling curve defined below. Off this curve we focus on $M>0$.
By a supersolution of \eqref{eq}, we mean a solution of \eqref{ineq}.
We consider continuous viscosity solutions in the space
\[
 L^1_{2s}(\R^n)=\left\{v\in L^1_{\loc}(\R^n)\ \bigg|\
 \int_{\R^n}\frac{|v(y)|}{1+|y|^{n+2s}}\,dy<\infty\right\}.
\]
For $v\in L^1_{2s}(\R^n)$ of class $C^{1,\gamma}$ near $x$, with
$0<\gamma<1$ and $1+\gamma>2s$, we use the normalization
\[
 (-\Delta)^s v(x)=\cn\pv\int_{\R^n}
      \frac{v(x)-v(z)}{|x-z|^{n+2s}}\,dz,\qquad
 \cn=\frac{4^s s\,\Gamma(n/2+s)}{\pi^{n/2}\Gamma(1-s)} .
\]
With Fourier phase $-ix\cdot\xi$, the symbol of $(-\Delta)^s$ is $|\xi|^{2s}$. We impose no boundedness
or pointwise decay assumption at infinity. The precise definition of a
viscosity solution is given in Section~\ref{tests}. Write
\[
 p_{Se}=\frac{n}{n-2s},\qquad p_S=\frac{n+2s}{n-2s}
\]
for the Serrin and Sobolev exponents, respectively. For $M=0$, the equation admits no positive solution for
$1<p<p_S$, whereas positive solutions exist at $p=p_S$.
We show that, for each $M>0$, the same exponent $p_S$
is the sharp threshold for $q$ ensuring nonexistence of
positive solutions simultaneously for all $1<p\le p_S$.

\subsection{Background and motivation}\label{background}

We first recall some results for the fractional Lane--Emden equation
\begin{equation}\label{pure}
	(-\Delta)^s u=u^p\qquad\text{in }\R^n.
\end{equation}
At $p=p_S$, the critical bubble
\begin{equation}\label{bubble}
 U(x)=U(0)(1+|x|^2)^{-(n-2s)/2},\quad
 U(0)^{p_S-1}=2^{2s}\frac{\Gamma(n/2+s)}{\Gamma(n/2-s)},\quad U(0)>0,
\end{equation}
and its translates and dilates are positive solutions. The function $U^{p_S}$
is an extremal for the sharp symmetric Hardy--Littlewood--Sobolev
inequality with kernel $|x-y|^{2s-n}$ \cite{Lieb}. With our normalization,
its Riesz potential is $U$.
Chen, Li, and Ou \cite{CLO} classified positive regular solutions of the
critical integral equation. For $1<p<p_S$, Li \cite{YYL} and
Chen, Li, and Ou \cite{CLOsub} ruled out positive regular solutions
of the corresponding integral equation.  For \eqref{pure}, Zhuo, Chen, Cui, and Yuan \cite{ZCCY} established
a Liouville theorem for strong solutions. Chen, Li, and Li \cite{CLL}
gave a direct proof by the method of moving planes, and Barrios and
Quaas \cite[Theorem~1.1]{BQhenon} proved subcritical nonexistence for
locally bounded positive distributional solutions.
Chen, Li, and Zhang \cite{CLZ} used the method of moving spheres to
classify nonnegative $C^{1,1}_{\loc}\cap L^1_{2s}$ solutions of
$(-\Delta)^su=g(u)$ for nonnegative, locally bounded $g$ such that
$g(r)/r^{p_S}$ is nonincreasing. Wang and Xie \cite[Theorem~1.1]{WX}
proved a subcritical Liouville theorem for nonnegative entire weak
solutions of the fractional $m$-Laplacian equation. For $m=2$, their
result covers the full range $1<p<p_S$. The comparison argument in
Proposition~\ref{boundedcentres} recovers this conclusion directly
for viscosity solutions. For supersolutions, the decay of the fundamental solution leads to
the Serrin exponent $p_{Se}$ \cite{FQ}.
When $1<p\le p_{Se}$ and $M\ge0$, every nonzero supersolution of
\eqref{eq} is positive by the zero test and satisfies
$(-\Delta)^su\ge u^p$. R.~Biswas and Quaas \cite{BQext} proved a
nonexistence theorem for positive supersolutions in exterior domains.
Their theorem rules out such a supersolution, since
$\liminf_{r\downarrow0}r^p/r^{p_{Se}}>0$.

For the local Lane--Emden equation
\begin{equation}\label{laneemden}
 -\Delta u=u^p\qquad\text{in }\R^n,
\end{equation}
Gidas and Spruck \cite{GS} proved nonexistence of positive solutions
in the subcritical range $1<p<(n+2)/(n-2)$ for $n\ge3$.
At the critical exponent, Caffarelli, Gidas, and Spruck \cite{CGS}
classified the positive solutions. For the equation
\begin{equation}
 -\Delta u=u^p+M|Du|^q,
\end{equation}
Bidaut-V\'eron, Garcia-Huidobro, and V\'eron obtained a priori estimates
and Liouville theorems \cite{BGV} and studied radial solutions
\cite{BGVrad}. They later corrected the proof of Theorem~B$'$-2
in \cite{BGV} (see \cite{BGVcorr}). On the scaling curve $q=2p/(p+1)$,
they proved nonexistence for sufficiently large positive $M$ and,
when $n\ge3$ and $1<p<(n+2)/(n-2)$, for sufficiently small $|M|$
\cite[Theorems~C and~E]{BGV}.
On the same curve, Ma, Wu, and Zhang \cite[Theorem~1.4]{MWZ}
proved nonexistence for every $M>0$ when $n\ge3$ and
$1<p\le(n+2)/(n-2)$. For independent exponents, Liang and Zhang
\cite{LZ} studied gradient estimates for the Laplacian.
For the local $m$-Laplacian, Filippucci, Sun, and Zheng \cite{FSZ}
established a priori bounds and Liouville theorems in Euclidean
domains, and He and Wang \cite{HW} obtained gradient bounds on
complete Riemannian manifolds. Cirant and Goffi \cite{CG} treated
fully nonlinear inequalities with superlinear first-order terms.

For the fractional equation \eqref{eq}, the scaling curve depends on $s$.
For $u_\la(x)=\la^\al u(\la x)$, $\la>0$, a change of variables gives
\begin{equation}\label{scale}
 (-\Delta)^s u_\la
 =\la^{\al+2s-\al p}u_\la^p+
 M\la^{\al+2s-q(\al+1)}|Du_\la|^q .
\end{equation}
The same identity holds for viscosity tests after dilation of the contact ball. With
$\al=2s/(p-1)$, only the gradient coefficient changes. If $M\ne0$, both
coefficients are invariant under all these dilations precisely on the curve
\begin{equation}\label{qs}
 q=q_s(p):=\frac{2s p}{p-1+2s}.
\end{equation}
At $s=1$, this curve reduces to $q=2p/(p+1)$.

For $s>1/2$, Barrios, Del Pezzo, Garc\'ia-Meli\'an, and Quaas
\cite[Theorem~1.2]{BDGQ} proved an existence theorem on bounded
$C^2$ domains with zero exterior data. The perturbations they considered
include $M|Du|^q$ for $1<p\le p_{Se}$ and $1<q<q_s(p)$.
In the whole space, these parameters preclude even positive supersolutions for $M\ge0$. For $s>1/2$, Barrios and Del Pezzo \cite{BDP} studied positive
supersolutions of $(-\Delta)^su+|Du|^q=\la f(u)$ in exterior domains.
For $1<p<p_{Se}$, the scaling curve \eqref{qs} lies on the boundary
$p=(2s-1)q/(2s-q)$ of the first nonexistence range in
\cite{BDP}, where the supersolution is
assumed not to blow up at infinity. On this curve, for
$1+2s/n<p\le p_{Se}$, they constructed bounded positive exterior
supersolutions for $f(u)=u^p$ and small $\la>0$
\cite{BDP}. Replacing $u$ by
$\la^{1/(p-1)}u$ gives $M=-\la^{(1-q)/(p-1)}\to-\infty$ as
$\la\downarrow0$. In the whole space we determine exactly which
negative coefficients are admissible, without a growth assumption,
for every $0<s<1$.

For $p>p_{Se}$ and $M>0$, we can compare \eqref{ineq} with an inequality
involving a product. At a lower contact with test gradient $\xi$, the
weighted arithmetic--geometric mean inequality gives
\[
 u^p+M|\xi|^q\ge
 \frac{M^\theta}{\theta^\theta(1-\theta)^{1-\theta}}\,
 u^{p(1-\theta)}|\xi|^{q\theta},\qquad 0<\theta<1 .
\]
Bhakta, Biswas, and Sen \cite{BBS} proved a Liouville theorem for
supersolutions of fractional $p$-Laplacian equations with a product
on the right-hand side. Applying their theorem with operator exponent
two, we can exclude nonzero nonnegative solutions of \eqref{ineq} when
\[
 \begin{cases}
 0<q<q_s(p),& 2s\le1,\\[3pt]
 \displaystyle 0<q<\frac{(n-2s)p}{(n-2s)p-(2s-1)},&2s>1 .
 \end{cases}
\]
Indeed, taking $q\theta$ sufficiently close to $\min\{q,2s,1\}$ from below gives
\[
 (n-2s)p(1-\theta)+(n+1-2s)q\theta<n .
\]
A spatial dilation absorbs the positive coefficient since $2s-q\theta>0$. The
product theorem gives constancy, and testing with that constant in the original
inequality gives $u\equiv0$.

For $2s>1$, dropping $u^p$ yields nonexistence throughout the larger
range $0<q\le q_s(p_{Se})=n/(n+1-2s)<2s$.
Indeed, setting $m=2$ and the exponent of $u$ equal to zero in the
theorem of Liu and Shi \cite[Theorem~1.3]{LSm}, we find that every positive supersolution
of $(-\Delta)^su=M|Du|^q$ in this range is constant.
Inequality \eqref{ineq} excludes positive constants.
Here and below, we use \cite{LSm} with our normalization of $(-\Delta)^s$.
For $p>p_{Se}$, this range still ends below $q_s(p)$.

Two questions arise. For fixed $M>0$, how far beyond the scaling
curve does nonexistence for \eqref{eq} extend simultaneously for
$1<p\le p_S$? On the curve itself, for which $p>1$ and $M\in\R$
does \eqref{ineq} admit a positive solution?

\subsection{Main results}\label{results}

Our first theorem gives the sharp threshold for the gradient
exponent $q$ at each fixed $M>0$.

\begin{theorem}\label{main}
Let $n\ge2$ and $0<s<1$.
\begin{enumerate}
\item[\rm (i)] If $M>0$, $1<p\le p_S$, and $0<q\le p_S$, then every
nonnegative solution of \eqref{eq} is identically zero.
\item[\rm (ii)] If $q>p_S$, then there exists
$\delta_0=\delta_0(n,s,q)\in(0,p_S-p_{Se})$ such that, for every
$p\in(p_S-\delta_0,p_S)$ and every $M>0$, equation \eqref{eq}
admits a positive radial solution satisfying
\[
 0<\lim_{r\to\infty}r^{n-2s}u(r)<\infty .
\]
\end{enumerate}
\end{theorem}

In particular, at $p=p_S$, even an arbitrarily small $M>0$ rules out
positive solutions for $q\le p_S$. For $q>p_S$, the interval in part~(ii)
is independent of $M$ but may shrink as $q\downarrow p_S$. The construction
does not cover the endpoint $p=p_S$.

Since $q_s(p)<p$, Theorem~\ref{main}(i) covers the scaling curve
up to $p=p_S$ for $M>0$. When $M<0$, a second exponent enters through
the local integrability of $|x|^{-\al}$, where $\al=2s/(p-1)$. Indeed,
$\al<n$ precisely when $p>p_L$, with
\[
 p_L=1+\frac{2s}{n}<p_{Se}<p_S.
\]

\Needspace{11\baselineskip}
\begin{theorem}\label{coefficient}
Let $q=q_s(p)$.
\begin{enumerate}
\item[\rm (i)] If $p>1$, then there exists $M_0=M_0(n,s,p)>0$ such
that \eqref{eq} has only the zero solution for $M\ge M_0$.
\item[\rm (ii)] If $1<p\le p_L$, then \eqref{eq} has only the zero
solution for every $M\in\R$.
\item[\rm (iii)] If $p_L<p<p_S$, then there exists $\eps_0=\eps_0(n,s,p)>0$
such that \eqref{eq} has only the zero solution for $M\ge-\eps_0$.
One can choose $\eps_0$ so that $\eps_0\to\infty$ as $p\downarrow p_L$.
\end{enumerate}
\end{theorem}

Part~(i) includes $p>p_S$. Parts~(i) and~(iii) give fractional
counterparts of Theorems~C and~E in \cite{BGV}. The critical bubble at
$M=0$ excludes $p=p_S$ in part~(iii). In part~(ii) we can rule out
even positive supersolutions.

For $0<\beta<n$ and $x\ne0$, write
$(-\Delta)^s|x|^{-\beta}=\cpow(\beta)|x|^{-\beta-2s}$, where
\begin{equation}\label{powconst}
 \cpow(\beta)=2^{2s}
 \frac{\Gamma((n-\beta)/2)\Gamma((\beta+2s)/2)}
 {\Gamma(\beta/2)\Gamma((n-2s-\beta)/2)},\qquad \cpow(n-2s)=0 .
\end{equation}
The sign change of $\cpow(\al)$ at $p=p_{Se}$ leads to both positive and negative thresholds.

\Needspace{14\baselineskip}
\begin{theorem}\label{super}
Let $p>1$, $q=q_s(p)$, $\al=2s/(p-1)$, and $M\in\R$.
A positive supersolution of \eqref{eq} exists if and only if $p>p_L$
and there is an $A>0$ such that
\begin{equation}\label{amplitude}
 A^{p-1}+M\al^q A^{q-1}\le\cpow(\al).
\end{equation}
For $p>p_L$ and $\mu\ge0$, a positive entire supersolution $u$ satisfying $\liminf_{|x|\to\infty}|x|^\al u(x)=\mu$
exists if and only if $\mu$ belongs to the closure of the
set of all $A>0$ satisfying \eqref{amplitude}. Each value in this
closure is attained as a limit by a smooth, bounded, positive radial
supersolution for which \eqref{ineq} is strict everywhere.
\end{theorem}

The following corollary gives the explicit range of $M$
for the existence of positive supersolutions and reveals
a gap between solutions and supersolutions when $s=1/2$.
\Needspace{15\baselineskip}
\begin{cor}\label{ranges}
Let $p>p_L$, $q=q_s(p)$, and $\al=2s/(p-1)$.

\smallskip
\noindent\textup{(i)} Positive supersolutions of \eqref{eq} exist
precisely for the coefficients $M$ listed below.
\begin{center}
\normalfont
\renewcommand{\arraystretch}{1.23}
\begin{tabular}{@{}lccc@{}}
\toprule
 & $0<s<1/2$ & $s=1/2$ & $1/2<s<1$\\
\midrule
$p_L<p<p_{Se}$ & $M<0$ & $M<\cpow(\al)/\al$ & $M\le M_*<0$\\
$p=p_{Se}$ & $M<0$ & $M<0$ & $M<0$\\
$p>p_{Se}$ & $M\le M_*$, $M_*>0$ & $M<\cpow(\al)/\al$ & $M\in\R$\\
\bottomrule
\end{tabular}
\end{center}
In the two cases where $(1-2s)\cpow(\al)>0$, the maximum
\begin{equation}\label{optimalM}
 M_*=\al^{-q}\max_{A>0}
 \big\{\cpow(\al)A^{1-q}-A^{p-q}\big\}
 \quad\text{is attained uniquely at}\quad
 A_*^{p-1}=\frac{1-2s}{p}\cpow(\al).
\end{equation}

\noindent\textup{(ii)} If $s=1/2$, there exists $\eta=\eta(n,p)>0$
such that \eqref{eq} has no positive solution for
\begin{equation}\label{halfgap}
 M\ge\cpow(\al)/\al-\eta .
\end{equation}
\end{cor}

At either threshold $M_*$, all positive supersolutions have the same
weighted lower limit $A_*$ at infinity (Remark~\ref{residual}).
For $s<1/2$ and $p>p_{Se}$, the bound for $M>0$ improves on the
product bound unless $\al$ maximizes $\cpow(\beta)/\beta^{2s}$
(Remark~\ref{product}). For $s>1/2$ and $p_L<p<p_{Se}$, there is no
positive solution for $M>M_*$. A strict supersolution at $M=M_*$
does not settle existence for the equation there. When $s=1/2$, each $M\in[\cpow(\al)/\al-\eta,\cpow(\al)/\al)$ admits
positive supersolutions but no positive solutions, even for $p>p_S$.

\smallskip
\noindent\emph{Ideas of the proofs.}
In Theorem~\ref{main}(i), we vary the centre of inversion
to compare test gradients at inverse points. At $p=q=p_S$, the gradient
terms cancel for a fixed radius. If comparison fails, an integral inequality forces
inversion symmetry of the limiting profile. Comparison at other centres
then identifies the profile as a critical bubble, contradicting the
limiting equation. We prove Theorem~\ref{main}(ii) by perturbing the critical bubble.
The projection of the gradient source onto the dilation mode vanishes
at $q=p_S$ and is positive for $q>p_S$. A uniform weighted gradient estimate
allows us to remove the regularization even when $2s\le1$. On the scaling curve, an annular mass bound yields $p_L$ and allows
tests at infinity even for $M<0$. Compactness gives Theorem~\ref{coefficient}(iii) and
Corollary~\ref{ranges}(ii). We attain $M_*>0$ with a smooth power
and $M_*<0$ by smoothing a shifted radial power. Averages of smooth
powers realize zero amplitude when admissible.

The paper is organized as follows. In Section~\ref{basic}, we recall
the notion of viscosity solutions and establish several a priori
estimates. In Section~\ref{contacts}, we prove Theorem~\ref{main}(i)
by the method of moving spheres. Section~\ref{projection} is devoted
to the linearized equation at the critical bubble and the associated
weighted estimates. In Section~\ref{construction}, we construct a
branch of positive radial solutions below the Sobolev exponent and
complete the proof of Theorem~\ref{main}(ii). Finally, in
Section~\ref{scaling}, we establish the nonexistence results for
the equation on the scaling curve and characterize the existence
and asymptotic behaviour of positive supersolutions, proving
Theorems~\ref{coefficient} and~\ref{super} and
Corollary~\ref{ranges}.

\section{Preliminaries and a priori estimates}\label{basic}
In this section, we recall the notion of viscosity solutions
and establish a stability result. We then derive tail and
mass estimates, a bound on the rescaled gradient coefficient,
and a local H\"older estimate. 

\subsection{Viscosity tests and stability}\label{tests}
We write $B_R=B_R(0)$ and $\fint_B v=|B|^{-1}\int_B v$. Positive
constants $c$ and $C$ may change from line to line. For nonnegative quantities
$A$ and $B$, we write $A\asymp B$ if $C^{-1}B\le A\le CB$ for some
$C\ge1$ independent of the variables under consideration. Let $u\in C(\R^n)\cap L^1_{2s}(\R^n)$. Given $x\in\R^n$ and $\rho>0$,
let $\phi$ be of class $C^2$ in a neighbourhood of $\overline{B_\rho(x)}$,
with $\phi(x)=u(x)$. We say that $\phi$ touches $u$ from below
at $x$ in $B_\rho(x)$ if $\phi\le u$ in this ball, and from above
if $\phi\ge u$ there. In either case, $x$ is called a contact point. Set
\[
 u_{\phi,\rho}(z)=
 \begin{cases}
 \phi(z),& z\in B_\rho(x),\\
 u(z),& z\notin B_\rho(x).
 \end{cases}
\]
At the contact point, we use the split integral formulation in \cite{BI,CS},
\[
 \begin{aligned}
 (-\Delta)^s u_{\phi,\rho}(x)
 =\cn\pv\int_{B_\rho(x)}
       \frac{\phi(x)-\phi(z)}{|x-z|^{n+2s}}\,dz+\cn\int_{\R^n\setminus B_\rho(x)}
       \frac{u(x)-u(z)}{|x-z|^{n+2s}}\,dz .
 \end{aligned}
\]

\begin{definition}
Let $u\in C(\R^n)\cap L^1_{2s}(\R^n)$ be nonnegative.
We say that $u$ is a \emph{viscosity supersolution} of \eqref{eq}
if, for every $x\in\R^n$ and $\rho>0$,
\[
(-\Delta)^s u_{\phi,\rho}(x)\ge u(x)^p+M|D\phi(x)|^q
\]
whenever a test function $\phi$ touches $u$ from below at $x$
in $B_\rho(x)$. Similarly, $u$ is a \emph{viscosity subsolution}
of \eqref{eq} if, for every $x\in\R^n$ and $\rho>0$,
\[
(-\Delta)^s u_{\phi,\rho}(x)\le u(x)^p+M|D\phi(x)|^q
\]
whenever a test function $\phi$ touches $u$ from above at $x$
in $B_\rho(x)$. A \emph{viscosity solution} of \eqref{eq} is a
function that is both a viscosity supersolution and a viscosity
subsolution of \eqref{eq}.
\end{definition}

For \eqref{ineq}, only tests from below are required. In either
case, we allow $D\phi(x)=0$. For an equation in an open set
$\Omega\subset\R^n$, we require $x\in\Omega$ and
$\overline{B_\rho(x)}\subset\Omega$, but the tail integral still
involves $u$ on all of $\R^n\setminus B_\rho(x)$.
By symmetry, the first term in the split integral equals
\[
 \frac{\cn}{2}\int_{B_\rho}
 \frac{2\phi(x)-\phi(x+h)-\phi(x-h)}{|h|^{n+2s}}\,dh .
\]
Its absolute value is at most $C\|D^2\phi\|_{L^\infty(B_\rho(x))}\rho^{2-2s}$.

As long as the contact inequality holds in $B_\rho(x)$, the map
$\rho\mapsto(-\Delta)^s u_{\phi,\rho}(x)$ is nondecreasing for a lower
test and nonincreasing for an upper test. Hence, it suffices to check the inequalities
for all sufficiently small $\rho$. We may also replace the ball by
a bounded open contact neighbourhood or use a global test in
$L^1_{2s}(\R^n)$ that is $C^2$ near $x$. If $u$ is $C^2$ near $x$,
the viscosity inequalities at $x$ agree with the pointwise ones.

For either sign of $M$, if a nonnegative supersolution vanishes at $x$,
then it vanishes identically. Indeed, testing from below with $\phi=0$
gives
\[
 0\le -\cn\int_{\R^n\setminus B_\rho(x)}
 \frac{u(z)}{|x-z|^{n+2s}}\,dz\le0
 \qquad\text{for every }\rho>0.
\]
The conclusion follows from the continuity of $u$.

We shall use the following stability result when passing to the limit
in rescaled and regularized equations. For the equation below, we
apply the same tests to $v_j$ without a sign restriction. We add
$-\eps_j\Delta\phi(x)$ to the left-hand side of each test inequality
and replace the right-hand side by $F_j(x,v_j(x),D\phi(x))$.

\begin{lemma}\label{stability}
Let $\eps_j\ge0$ tend to zero, and let $F_j$ be continuous functions
converging locally uniformly to $F$. Suppose that
$v_j\in C(\R^n)\cap L^1_{2s}(\R^n)$ are viscosity solutions of
\[
 \big((-\Delta)^s-\eps_j\Delta\big)v_j=F_j(x,v_j,Dv_j)
 \qquad\text{in }\R^n.
\]
If $v_j\to v$ locally uniformly and in $L^1_{2s}(\R^n)$, then $v$ is
a viscosity solution of $(-\Delta)^s v=F(x,v,Dv)$ in $\R^n$.
If $v_j\ge0$ for all $j$, it suffices to assume local uniform convergence
of $F_j$ for nonnegative values of the scalar argument.
\end{lemma}
\begin{proof}
Choose a subsequence such that
$\sum_k\|v_{j_k}-v\|_{L^1_{2s}(\R^n)}<\infty$.
By local uniform convergence, $R=\sup_k|v_{j_k}|$ is continuous, and
$R\le |v|+\sum_k|v_{j_k}-v|$ gives $R\in L^1_{2s}(\R^n)$.
Thus, $R$ provides the common growth bound in \cite[Theorem~1]{BI}.
Indeed, for fixed $\rho>0$ and $x$ in a compact set, the tail kernel
is bounded by $C_\rho/(1+|z|^{n+2s})$, with $C_\rho$ depending on the set.
With $\ell$ denoting the value of $-(-\Delta)^s v_j$, the nonlinearities
$-\ell-\eps_j\operatorname{tr}X-F_j(x,r,\xi)$ are degenerate elliptic
and converge locally uniformly to $-\ell-F(x,r,\xi)$.
Since both half-relaxed limits equal $v$, the theorem
gives both viscosity inequalities. If $v_j\ge0$, replace the scalar
argument $r$ in $F_j$ and $F$ by $\max\{r,0\}$.
\end{proof}

\subsection{Powers and quadratic lower tests}\label{powers}
For $0<\beta<n$ and $x\ne0$, we have
\begin{equation}\label{power}
 (-\Delta)^s |x|^{-\beta}=\cpow(\beta)|x|^{-\beta-2s},
\end{equation}
where $\cpow$ is given by \eqref{powconst}. See \cite{CW}
with $\tau=-\beta$ and, for $0<\beta\le n-2s$, \cite{GRSZ} with their parameter $\alpha$ set equal to $2s$.
The range $n-2s<\beta<n$ is needed in Section~\ref{scaling}.
In this range, $\cpow(\beta)<0$ since $(n-2s-\beta)/2\in(-s,0)$.

At $\beta=n-2s$, the power is $s$-harmonic away from the origin.
With our normalization, the Riesz kernel used in Section~\ref{projection}
satisfies
\[
 G_0(x)=\frac{\Gamma(n/2-s)}{2^{2s}\pi^{n/2}\Gamma(s)}|x|^{2s-n},
 \qquad (-\Delta)^s G_0=\delta_0^{\rm Dirac},
\]
where $\delta_0^{\rm Dirac}$ is the unit point mass at the origin.

For the exterior comparisons below, we need a strict inequality.
Smooth $|x|^{-\beta}$ inside $B_2$ and add a nonnegative smooth bump
supported there so that the resulting positive function $\psi_\beta$
satisfies $\int_{B_2}(\psi_\beta(z)-|z|^{-\beta})\,dz>0$.
Since $|x|^{n+2s}/|x-z|^{n+2s}\to1$ uniformly for $z\in B_2$ as
$|x|\to\infty$, the perturbation strictly decreases the fractional
Laplacian for large $|x|$. Thus, by \eqref{power},
\begin{equation}\label{barrier}
 \psi_\beta(x)=|x|^{-\beta},\qquad
 (-\Delta)^s\psi_\beta(x)<\cpow(\beta)|x|^{-\beta-2s}
 \quad\text{for all sufficiently large }|x|.
\end{equation}

We use the quadratic lower test of \cite{LSm}, retaining the
dependence on the value at the centre needed for Theorem~\ref{main}(i).

\begin{lemma}\label{mass}
	Let $v\in C(\R^n)\cap L^1_{2s}(\R^n)$ be positive.
	
	\begin{enumerate}
		\item[\rm (i)] If $(-\Delta)^s v\ge0$ in $\R^n$ in the viscosity
		sense, then, for every $x\in\R^n$ and $T>0$,
		\begin{equation}\label{tail}
			\int_{|h|>T}\frac{v(x+h)}{|h|^{n+2s}}\,dh
			\le CT^{-2s}v(x),
			\qquad \fint_{B_T(x)}v\le Cv(x).
		\end{equation}
		Moreover,
		\[
		v(x)\ge c\bigg(\inf_{B_{R_0}}v\bigg)(1+|x|)^{2s-n}
		\qquad\text{for all }x\in\R^n.
		\]
		
		\item[\rm (ii)] Suppose that $(-\Delta)^s v\ge F(v,Dv)$ in
		$\R^n$ in the viscosity sense, with no sign restriction on $F$.
		For $x\in\R^n$ and $H>0$, let $w$ be a minimizer of
		\[
		v(z)+\frac{v(x)}{H^2}|z-x|^2
		\qquad\text{over }z\in\R^n.
		\]
		Then $|w-x|<H$, $v(w)\le v(x)$, and
		\begin{equation}\label{quad}
			F\left(v(w),-\frac{2v(x)}{H^2}(w-x)\right)
			+\cn\int_{|z-w|>H}\frac{v(z)}{|z-w|^{n+2s}}\,dz
			\le Cv(x)H^{-2s}.
		\end{equation}
	\end{enumerate}
	Here, $c$, $C$, and $R_0$ are positive constants depending
	only on $n$ and $s$.
\end{lemma}
\begin{proof}
We first prove (ii). The minimum exists by continuity and coercivity. Comparison with $z=x$
and positivity give $|w-x|<H$ and $v(w)\le v(x)$. Thus,
\[
 z\longmapsto v(w)+\frac{v(x)}{H^2}\big(|w-x|^2-|z-x|^2\big)
\]
touches $v$ from below at $w$. On $B_H(w)$, the linear term vanishes by symmetrization. The quadratic part contributes at most
$C v(x)H^{-2}\int_0^H r^{1-2s}\,dr\le C v(x)H^{-2s}$,
and the exterior contribution of $v(w)$ satisfies the same bound. The supersolution
inequality now gives \eqref{quad}, with $C$ depending only on $n,s$.

To prove (i), take $F=0$ in \eqref{quad}. Set $H=T/2$ and use
$|z-w|\le3|z-x|/2$ when $|z-x|>T$ to get the tail estimate. Applying the tail
estimate at radius $T/2$ gives $\int_{T/2<|z-x|<T} v(z)\,dz\le C T^n v(x)$.
Summation over dyadic annuli gives the mean bound. For the lower bound, choose $R_0>2$ so that $(-\Delta)^s\psi_{n-2s}<0$ outside $B_{R_0}$
in \eqref{barrier}. Take $a=(\inf_{B_{R_0}} v)/(\sup_{B_{R_0}}\psi_{n-2s})$. A
negative infimum of $v-a\psi_{n-2s}$ would be attained outside the ball, since
$v\ge0$ and $\psi_{n-2s}$ tends to zero. At a minimum, the function $a\psi_{n-2s}$
shifted by this infimum would contradict the supersolution inequality. Hence, $v\ge
a\psi_{n-2s}$ everywhere.
\end{proof}

\subsection{Mass bounds and contact at infinity}\label{annulus}

\begin{lemma}\label{liminf}
Let $u>0$ be a supersolution of \eqref{eq} and $\al=2s/(p-1)$.
Suppose that $M\ge0$ or $q=q_s(p)$. Then $\al<n$ and
\begin{equation}\label{ballmass}
 \int_{B_R(b)}u\le C R^{n-\al},\ b\in\R^n,\ R>0,
 \qquad \mu=\liminf_{|x|\to\infty}|x|^\al u(x)<\infty ,
\end{equation}
where $C$ depends only on $n,s,p,M$.
If $\mu>0$ and either $M=0$ or $q=q_s(p)$, then
\begin{equation}\label{mu}
 \mu^p+M(\al\mu)^q\le\cpow(\al)\mu .
\end{equation}
\end{lemma}
\begin{proof}
For the mass estimate we may drop the gradient term when $M\ge0$.
Thus it suffices to consider $M\le0$ and $q=q_s(p)$, choosing this
value of $q$ also when $M=0$. Set $v(x)=R^\al u(b+Rx)$.
Since $\al p=\al+2s=q(\al+1)$, the inequality is unchanged.
Fix a nonzero $\eta\in C_c^\infty(\{2<|x|<3\})$ and set $\phi=\eta^2$.
The minimum $A=\min_{\phi>0}v/\phi$ is attained at some $z$ with
$\phi(z)>0$ because $v$ has a positive minimum on the support of $\phi$.

We have $v\ge A\phi$ everywhere, with equality at $z$. Test from
below with $A\phi$ in a ball of radius less than one. In the exterior
integral, retain the difference $v-A\phi$ on $B_1$, where $\phi=0$
and $|y-z|<4$. This gives
\begin{equation}\label{annulartest}
 \frac{\cn}{4^{n+2s}}\int_{B_1}v
 \le A(-\Delta)^s\phi(z)+|M|A^q|D\phi(z)|^q-(A\phi(z))^p .
\end{equation}
On $\operatorname{supp}\phi$ we have $(-\Delta)^s\phi\le C\phi-c$
for some $c>0$. Indeed, the fractional Laplacian is continuous and
strictly negative at every zero of $\phi$ in this compact set.
Since $|D\phi|\le C\sqrt{\phi}$, Young's inequality gives
\[
 |M|A^q|D\phi|^q\le \tfrac12(A\phi)^p+C A^{pq/(2p-q)},
 \qquad \frac{pq}{2p-q}=\frac{sp}{p-1+s}<1 .
\]
Using $\sup_{t\ge0}(Ct-t^p/2)<\infty$ in \eqref{annulartest}, we
obtain a bound for $A$ and $\int_{B_1}v$ independent of $b,R$.
Scaling back gives the mass bound in \eqref{ballmass}.

If $\al>n$, letting $R\to\infty$ contradicts positivity. If $\al=n$,
then $u\in L^1(\R^n)$ and, with $b=0$,
\[
 A\int_{\R^n}\phi\le\int_{2R<|x|<3R}u(x)\,dx\longrightarrow0 .
\]
The right-hand side of \eqref{annulartest} is at most $CA+C|M|A^q$,
whereas the left-hand side tends to a positive number. Thus $\al<n$.
Averaging over $B_{2R}\setminus B_R$ now gives $\mu<\infty$.

To prove \eqref{mu}, return to the original inequality and choose $R_j\to\infty$ and rotations
$O_j$ so that $v_j(z)=R_j^\al u(R_j O_j z)$ satisfies $v_j(e_1)\to\mu$.
By \eqref{scale}, the supersolution inequality is unchanged.
On every compact subset of
$\R^n\setminus\{0\}$, we have $v_j(z)\ge(\mu-o(1))|z|^{-\al}$ uniformly. For
$\eps>0$, minimize
\[
 v_j(z)-\phi(z),\qquad
 \phi(z)=\mu|z|^{-\al}-\eps|z-e_1|^2,
 \quad z\in\overline B_{1/4}(e_1).
\]
At any minimizer $z_j$, we have
$\eps|z_j-e_1|^2-o(1)\le v_j(z_j)-\phi(z_j)\le v_j(e_1)-\mu\to0$.
Hence, $z_j\to e_1$ and $v_j(z_j)\to\mu$. Use the shifted
lower test $\phi+v_j(z_j)-\phi(z_j)$ on $B_\rho(z_j)$ with $\rho=1/8$. The local
integral converges by symmetrization and $D\phi(z_j)\to-\al\mu e_1$. For every
$|h|\ge\rho$ except $h=-e_1$, we have $\liminf_j v_j(z_j+h)\ge\mu|e_1+h|^{-\al}$.
Fatou's lemma applied to the nonnegative endpoint values gives
\[
 \limsup_j\int_{|h|\ge\rho}\frac{v_j(z_j)-v_j(z_j+h)}{|h|^{n+2s}}\,dh
 \le \mu\int_{|h|\ge\rho}\frac{1-|e_1+h|^{-\al}}{|h|^{n+2s}}\,dh .
\]
The singularity at $-e_1$ is integrable since $\al<n$. Adding the local part gives \eqref{mu} up
to an error $C\eps$ on the right, which vanishes as $\eps\downarrow0$.
\end{proof}

Lemmas~\ref{mass} and~\ref{liminf} give a short proof of the Serrin
bound recalled in Section~\ref{background}.

\begin{cor}\label{serrin}
If $1<p\le p_{Se}$, $M\ge0$, and $q>0$, then every nonnegative
supersolution of \eqref{eq} is identically zero.
\end{cor}
\begin{proof}
A nonzero supersolution is positive and satisfies $(-\Delta)^s u\ge u^p$.
Set $\al=2s/(p-1)$ and let $\mu$ be as in Lemma~\ref{liminf}.
If $p<p_{Se}$, then $\al>n-2s$ and the lower bound in Lemma~\ref{mass}
contradicts the finiteness of $\mu$. For $p=p_{Se}$, that bound
gives $\mu>0$. Dropping the gradient term, we may apply
Lemma~\ref{liminf} with $M=0$ for any $q>0$. By \eqref{mu},
$\mu^p\le\mu\cpow(n-2s)=0$, a contradiction.
\end{proof}

\subsection{A bound for the rescaled coefficient}\label{bounds}
For $q>2s$, a lower contact controls how fast a normalized solution
can fall. For $q\le2s$, we adapt the upper contact argument of
\cite[Lemma~2.3]{LSm} to include the term $bv^p$.

\begin{lemma}\label{peak}
Suppose $v>0$, $v(0)=1$, and $(-\Delta)^s v=bv^p+B|Dv|^q$ in $\R^n$ in the viscosity sense, with $b,B\ge0$.
\par\smallskip\noindent{\upshape (a)} If $q>2s$ and $0<\gamma<1-2s/q$, then for
each $L>0$ either $B\le C_L=C(n,s,q,\gamma,L)$ or $v(z)\ge1-L|z|^\gamma$ for all
$z$.
\par\smallskip\noindent{\upshape (b)} Suppose $v\le1+\delta$ on $B_{KR}$, where
$K\ge4$ and $0<\delta<1$. Then there is a constant $\eta_0=\eta_0(n,s,p,q)>0$ such that
\begin{equation}\label{masslocal}
 \delta+K^{-2s}+bR^{2s}+B R^{2s-q}\delta^q\le\eta_0
 \quad\Longrightarrow\quad \fint_{B_R}v\ge1/2 .
\end{equation}
\end{lemma}
\begin{proof}
Minimize $v(y)+L|y|^\gamma$. If a minimizer satisfies $y\ne0$, then
$L|y|^\gamma\le1$. Use a constant minus $L|\cdot|^\gamma$ as a lower test on
$B_{|y|/2}(y)$. Its Hessian is bounded by $CL|y|^{\gamma-2}$ there, and outside we
use $v\ge0$. Thus, $B(L\gamma)^q\le C |y|^{(1-\gamma)q-2s}\le C_L'$. If the minimum
is at zero, we have the stated bound.

For (b), let $f(z)=v(Rz)$. Maximize $f(z)-4\delta|z|^2$ on $\overline B_1$. At the
maximum $z_0$, we have $|z_0|\le1/2$, $f(z_0)\ge1$, and a test gradient of size at
most $4\delta$. Use the quadratic upper test on $B_{1/8}(z_0)$, where its
contribution is at least $-C\delta$. On $B_K$ outside this ball, write the
numerator as $1+\delta-f$ plus a constant in $[-\delta,0]$. The negative
contribution from outside $B_K$ is bounded in magnitude by $CK^{-2s}$ by
\eqref{tail} at zero. Retaining only $D=B_1\setminus B_{1/8}(z_0)$ in the
nonnegative term yields
\[
 \int_D(1+\delta-f)\le C(\delta+K^{-2s}+bR^{2s}+B R^{2s-q}\delta^q).
\]
Since $|D|=(1-8^{-n})|B_1|$, the conclusion follows.
\end{proof}

\begin{prop}\label{bound}
Let $p>1$, $M>0$, $q\ge q_s(p)$, and $\al=2s/(p-1)$. If $u$ is a positive solution of \eqref{eq}, then
\begin{equation}\label{D}
 M u(x)^{(1+1/\al)(q-q_s(p))}\le C(n,s,p,q), \ x\in\R^n.
\end{equation}
\end{prop}
\begin{proof}
At a point of height $A=u(x)$, set $v(z)=u(x+A^{-1/\al}z)/A$.
Since $(1+1/\al)q_s(p)=p$, the hypotheses of Lemma~\ref{peak}
hold with $b=1$ and $B=MA^{(1+1/\al)(q-q_s(p))}$.
At a minimizer $w$ of $v(y)+|y|^2/T^2$,
\eqref{quad} gives
\begin{equation}\label{low}
 v(w)^p+B(2|w|/T^2)^q\le C T^{-2s},\qquad |w|<T.
\end{equation}
\smallskip
\noindent\textbf{Case 1.} $q>2s$.
Fix $\gamma\in(0,1-2s/q)$ and take $T$ so large that the right-hand side of
\eqref{low} is less than $2^{-p}$. Apply Lemma~\ref{peak}(a) with
$L=1/(2T^\gamma)$. The alternative $v\ge1/2$ on $B_T$ contradicts \eqref{low}.

\smallskip
\noindent\textbf{Case 2.} $q\le2s$.
We use a variant of the point selection argument in \cite{PQS}, with the relative
increase in height depending on the current coefficient. If the estimate fails, then, for arbitrarily large integers $j$,
we can choose a solution and an initial point with
$B\ge j^{2q}$. At each new point of height $A$, recall $B$ and set
\[
 \delta=j^{-1}B^{-1/q},\qquad R=j^2\delta .
\]
The radius $jR$ in the variables of $v$ corresponds to $j^3\delta A^{-1/\al}$ in
the variables of $u$. Move to a point within this distance of height
$A'>(1+\delta)A$ whenever possible. Since $B$ cannot decrease and $\delta<1$,
$A^{-1/\al}-(A')^{-1/\al}\ge c\delta A^{-1/\al}$. For fixed $j$, the total distance
is bounded by $Cj^3 A_{\rm initial}^{-1/\al}$. If this continued indefinitely, the
points would converge and their heights would be bounded by continuity. Then
$\delta$ would be bounded below by a positive constant, forcing geometric growth
of the heights.

At the stopping point, $v\le1+\delta$ on $B_{jR}$. With $K=j$ and $b=1$, the four
terms in \eqref{masslocal} are bounded by $j^{-3}$, $j^{-2s}$, $j^{-2s}$, and
$j^{-q}$, respectively, since $R=jB^{-1/q}\le j^{-1}$ and $2s-q\ge0$. Thus,
$\fint_{B_R}v\ge1/2$ for large $j$. Fix $T$ in \eqref{low}. Then $|w|\le C_T
B^{-1/q}= C_T R/j$ and $B_R\subset B_{2R}(w)$ eventually. By \eqref{tail},
$v(w)\ge c_0>0$ with $c_0$ independent of $T$. Choosing $T$ large before taking
$j$ large contradicts \eqref{low}.
\end{proof}

\subsection{A local H\"older estimate}\label{modulus}
For $p>1$, \eqref{qs} gives
\begin{equation}\label{qsident}
 q_s(p)-1=\frac{(2s-1)(p-1)}{p-1+2s},\qquad
 q_s(p)-2s=\frac{2s(1-2s)}{p-1+2s}.
\end{equation}
Thus, on the scaling curve, either $q\le1$ or $1<q<2s$. We use
the nonlocal Ishii--Lions method \cite{BQT}, reflecting small jumps
and comparing test gradients to allow either sign of $M$.

\Needspace{11\baselineskip}
\begin{lemma}\label{localmod}
Assume $0<q\le1$ or $1<q\le2s$. Let $v\ge0$ satisfy \eqref{eq} in $B_2(x_0)$ in
the viscosity sense, and suppose
\[
 |M|+\sup_{B_2(x_0)}v+
 \sup_{a\in B_1(x_0)}\int_{|h|\ge1/4}\frac{v(a+h)}{|h|^{n+2s}}\,dh\le A .
\]
Then for every $0<\gamma<\min\{1,2s\}$, we have
\[
 v(x_0)-v(y)\le C |x_0-y|^\gamma, \quad y\in B_1(x_0),
\]
where $C$ depends only on $n,s,p,q,\gamma,A$. For fixed $n,s,\gamma,A$,
the bound is uniform on compact $p$-intervals in $(1,\infty)$ along
$q=q_s(p)$.
\end{lemma}
\begin{proof}
Take $C_0=16A+1$ and maximize
\[
 v(x)-v(y)-L|x-y|^\gamma-C_0|x-x_0|^2
\]
on $\overline B_1(x_0)^2$. If the maximum is positive, then $|x-x_0|<1/4$ and
$0<|x-y|\le(A/L)^{1/\gamma}<1/4$ for large $L$.
Set $e=(x-y)/|x-y|$. Freezing one argument at a time gives an upper
test at $x$ and a lower test at $y$ with respective gradients
\[
 L\gamma |x-y|^{\gamma-1}e+2C_0(x-x_0)
 \quad\text{and}\quad L\gamma |x-y|^{\gamma-1}e .
\]
Use the same patch radius $\xi<|x-y|/4$ at both points. Let $\mathcal D_\xi$
denote the difference of the two tested operators, in that order. Subtracting the
inequalities yields
\[
 \mathcal D_\xi\le C\left(1+(L|x-y|^{\gamma-1})^{\max\{q-1,0\}}\right).
\]
For $q\le1$, use $\big||a|^q-|b|^q\big|\le|a-b|^q$, and for $q>1$, use the mean value theorem.

 On
$\xi<|h|<|x-y|/4$, pair a jump $h$ at $x$ with $h-2(e\cdot h)e$ at $y$. Reflection
preserves the kernel, and the new distance is $|x-y|+2e\cdot h>0$. By maximality,
averaging the two increments for $h$ and $-h$ bounds the numerator of the
difference from below by
\[
 \begin{aligned}
 &L\left(|x-y|^\gamma-
 \frac{(|x-y|+2e\cdot h)^\gamma+(|x-y|-2e\cdot h)^\gamma}{2}\right)-C_0|h|^2\\
 &\qquad\ge c L |x-y|^{\gamma-2}(e\cdot h)^2-C_0|h|^2 .
 \end{aligned}
\]

On $|x-y|/4\le |h|<1/4$, common jumps at $x$ and $y$ give the lower bound
$-C_0|h|^2$ after symmetrization. The remaining tail is bounded below by
hypothesis since $x,y\in B_1(x_0)$. At this fixed contact, the local test integrals
are $O_{L,x,y}(\xi^{2-2s})$. In polar coordinates,
$\int_{|h|<|x-y|/4}(e\cdot h)^2|h|^{-n-2s}\,dh=c|x-y|^{2-2s}$ for some
$c=c(n,s)>0$. Letting $\xi\downarrow0$ at fixed $L,x,y$ gives
\[
 cL|x-y|^{\gamma-2s}
 \le C\left(1+(L|x-y|^{\gamma-1})^{\max\{q-1,0\}}\right).
\]
Since $\gamma<2s$, this is impossible for large $L$ if $q\le1$. If $1<q\le2s$,
division by $L|x-y|^{\gamma-2s}$ leaves on the right
\[
 C L^{-1}|x-y|^{2s-\gamma}
   +C L^{q-2}|x-y|^{2s-1+(1-\gamma)(2-q)} .
\]
Both powers of $|x-y|$ are positive and $q<2$, again a contradiction.
All constants above are uniform for $p$ in a compact subinterval of
$(1,\infty)$ and $q=q_s(p)$. Indeed, $v^p$ is uniformly bounded on the
contact ball, and in the case $q>1$ we have $L^{q-2}\le L^{2s-2}$ for
$L\ge1$. Taking $x=x_0$ in the maximum inequality proves the lemma.
\end{proof}

\section{Nonexistence up to the Sobolev exponent}\label{contacts}

We prove Theorem~\ref{main}(i) using two families of spheres.
For $0<q\le Q$, we let the radius vary with the centre, where
\begin{equation}\label{balance}
 Q=\frac{n+2s}{n+1-2s},\qquad
 q_s(p)\le\max\{q_s(p_{Se}),q_s(p_S)\}<Q,\quad p_{Se}\le p\le p_S.
\end{equation}
Indeed, $q_s'(p)=2s(2s-1)/(p-1+2s)^2$ has constant sign, and
$q_s(p_{Se})=n/(n+1-2s)$ and $q_s(p_S)=(n+2s)/(n+2-2s)$ are both
less than $Q$. For $Q<q\le p_S$, we may assume $p>p_{Se}$ by
Corollary~\ref{serrin}. We then fix the radius and allow all centres.
The bounds in Sections~\ref{bounds} and~\ref{modulus} give the
compactness needed when the centres escape to infinity.

\subsection{Test functions at inverse points}\label{inverse}
Let $u$ be positive and continuous. We first explain why a
comparison on a single sphere does not directly control the
gradients of the two tests.
For inversion in the sphere of centre $a$ and radius $\la$, we write
\[
 e=\frac{x-a}{|x-a|},\quad t=\frac{\la}{|x-a|},\quad
 y=I(x)=a+t^2(x-a),\quad u_{a,\la}(x)=t^{n-2s} u(y)=V .
\]
If $\chi$ touches $u$ from above at $y$ and $\psi$ is its Kelvin transform,
then differentiation gives
\[
 t^{n+2-2s}|D\chi(y)|=
 \left|D\psi(x)+(n-2s)V\frac{x-a}{|x-a|^2}\right|.
\]
To handle the extra radial term, we vary the centre as well as
the exterior point. This allows us to vary the two contact points
independently. No equation for $u$ is needed in this step.

Let the centre vary in an open set and let $\la=\la(a)>0$ be smooth with
$|D\la|\le1/2$. Suppose that $|x-a|>\la$ and $m=u(x)-u_{a,\la}(x)\le0$ is minimal
over all exterior points and all admissible centres. Write $b=D\la(a)$.

\begin{lemma}\label{contactslem}
At such a minimum, there are a lower test $\phi$ at $x$ and an upper test $\chi$ at
$y$ for $u$. The Kelvin transform $\psi$ of $\chi$ for the original sphere
satisfies $D\psi(x)=D\phi(x)$. With $D_0=1+t^2+2te\cdot b$,
\begin{equation}\label{grad}
 D\phi(x)=-\frac{(n-2s)V}{|x-a|}\frac{e+tb}{D_0},\qquad
 D\chi(y)=-\frac{(n-2s) u(y)}{\la}\frac{te+b}{D_0}.
\end{equation}
In particular, $|D\phi(x)|\ge (n-2s)V/(6|x-a|)$ and
\begin{equation}\label{ratio}
 \frac{t^{n+2s} |D\chi(y)|^q}{|D\phi(x)|^q}
 =t^{(n+1-2s)(Q-q)}\left(\frac{|te+b|}{|e+tb|}\right)^q
 \le t^{(n+1-2s)(Q-q)}\left(\frac{t+1/2}{1+t/2}\right)^q.
\end{equation}
If the radius is independent of the centre, then
\begin{equation}\label{fixedratio}
 t^{n+2s}|D\chi(y)|^q=t^{(n-2s)(p_S-q)}|D\phi(x)|^q .
\end{equation}
\end{lemma}
\begin{proof}
For nearby $X,Y$, solve
\[
 \frac{\tau|X-Y|}{1-\tau^2}
 -\la\left(\frac{Y-\tau^2 X}{1-\tau^2}\right)=0 .
\]
At $(x,y,t)$, the derivative in $\tau$ is $|x-a|D_0/(1-t^2)>0$.
The implicit function theorem gives a smooth $\tau(X,Y)\in(0,1)$
for $X$ and $Y$ varying independently near $x$ and $y$. The new centre
$(Y-\tau^2 X)/(1-\tau^2)$ remains in the prescribed open set.
Thus, $u(X)-\tau(X,Y)^{n-2s}u(Y)\ge m$. Take
$\phi(X)=m+\tau(X,y)^{n-2s} u(y)$ and
$\chi(Y)=(u(x)-m)\tau(x,Y)^{2s-n}$. At the pair in question implicit differentiation gives
\[
 D_X\tau=-\frac{t(e+tb)}{|x-a|D_0},\qquad
 D_Y\tau=\frac{te+b}{|x-a|D_0},
\]
which yields \eqref{grad}. For the fixed sphere, $\tau(X,I(X))=\la/|X-a|$. Differentiating
$\psi(X)=\tau(X,I(X))^{n-2s}\chi(I(X))$ at $x$, the terms involving $DI(x)$ cancel because
\[
 (n-2s)t^{n-1-2s}u(y)D_Y\tau+t^{n-2s} D\chi(y)=0.
\]
The remaining term is $D\phi(x)$. Since $D_0\le3$ and $|e+tb|\ge1/2$, this vector is nonzero. Finally,
\[
 \frac{|te+b|^2}{|e+tb|^2}
 =1-\frac{(1-t^2)(1-|b|^2)}{|e+tb|^2}
 \le\frac{(t+|b|)^2}{(1+t|b|)^2}.
\]
The last quotient increases with $|b|$, giving \eqref{ratio}.
For $b=0$, we have $|D\chi(y)|/|D\phi(x)|=u(y)/V=t^{2s-n}$,
which gives \eqref{fixedratio}.
\end{proof}

Let $u$ now be a positive solution of \eqref{eq} with $M\ge0$.
At $p=q=p_S$, the source terms alone do not rule out a first loss
of comparison. We retain part of the exterior integral for use in
Section~\ref{fixed}.

\begin{lemma}\label{retain}
At a minimum as in Lemma~\ref{contactslem}, let $E=\{z:|z-a|>\la\}$,
$w=u-u_{a,\la}$, $l=\la/|z-a|$, and set
\[
 J=\int_{B_\la(a)}|x-z|^{-n-2s}\,dz,\qquad
 K_x(z)=|x-z|^{-n-2s}-l^{n+2s}|x-I(z)|^{-n-2s}.
\]
Then $K_x(z)>0$ on $E\setminus\{x\}$. For every compact $F\subset E\setminus\{x\}$,
\begin{equation}\label{ret}
 \begin{aligned}
 &u(x)^p-t^{(n-2s)(p_S-p)}V^p+M\big(|D\phi(x)|^q-t^{n+2s}|D\chi(y)|^q\big)
 \\ &\qquad\le \cn mJ-\cn\int_F (w-m)K_x\,dz .
 \end{aligned}
\end{equation}
If $p\le p_S$, $M(|D\phi(x)|^q-t^{n+2s}|D\chi(y)|^q)\ge0$, and $m<0$, then
\begin{equation}\label{J}
 \cn J\le pV^{p-1}.
\end{equation}
\end{lemma}
\begin{proof}
For smooth bounded functions, the fractional Kelvin transform formula
is given in \cite{RS} for the unit sphere.
We verify it here for patched tests. If $f\in L^1_{2s}$ is
$C^2$ near $y$, its Kelvin transform
$f_{a,\la}(z)=(\la/|z-a|)^{n-2s} f(I(z))$ satisfies
\begin{equation}\label{Kelvin}
 (-\Delta)^s f_{a,\la}(x)=t^{n+2s}(-\Delta)^s f(y).
\end{equation}
Indeed, write $f_{a,\la}(z)=l^{n-2s} f(y)+l^{n-2s}(f(I(z))-f(y))$. The first term
is $(-\Delta)^s$-harmonic at $x$ by \eqref{power}. For the second, set $\zeta=I(z)$. Then
$|y-\zeta|=tl|x-z|$ and $d\zeta=l^{2n}\,dz$, so
\[
 \frac{l^{n-2s}\,dz}{|x-z|^{n+2s}}
 =t^{n+2s}\frac{l^{2n}\,dz}{|y-I(z)|^{n+2s}}
 =t^{n+2s}\frac{d\zeta}{|y-\zeta|^{n+2s}}.
\]
The image of a deleted ball of radius $\rho$ differs from the centred ball of
radius $t^2\rho$ by a shell of thickness $O(\rho^2)$ at distance comparable to
$\rho$. The numerator is $O(\rho)$, so the error is $O(\rho^{2-2s})$ at a fixed
contact. The same substitution shows that Kelvin transformation preserves local
integrability and the tail condition, interchanging the two near the pole and
infinity.

Take $\rho$ small enough that $B_\rho(x)\subset E$ and both contacts are valid.
Patch the Kelvin transform $u_{a,\la}$ with $\psi$ on $B_\rho(x)$. The
corresponding patch of $\chi$ is on $I(B_\rho(x))$, which is allowed by the
neighbourhood convention. The lower test $\phi$ gives a lower bound for the first
operator at $x$. By covariance the upper test $\chi$ at $y$ gives an upper bound
for the second operator at $x$, with the factor $t^{n+2s}$. Their difference
therefore dominates the left side of \eqref{ret}. The local integral of the
difference of the two tests on $B_\rho(x)$ is $O(\rho^{2-2s})$. Since
$w(I(z))=-l^{2s-n}w(z)$ and $2n-(n-2s)=n+2s$, the remaining integral, without
$\cn$, is
\[
 \begin{split}
 mJ+m\int_E\frac{l^{n+2s}}{|x-I(z)|^{n+2s}}\,dz
 -\int_{E\setminus B_\rho(x)}(w-m)K_x\,dz
 +\int_{B_\rho(x)}\frac{(w-m)l^{n+2s}}{|x-I(z)|^{n+2s}}\,dz .
 \end{split}
\]
The last term tends to zero since the reflected kernel is bounded near $x$ at this
fixed contact. The second term is nonpositive, as $m\le0$. Positivity of $K_x$
follows from
$|x-I(z)|^2-l^2|x-z|^2=(1-l^2)(|x-a|^2-\la^2)$. For small $\rho$, the third term is
at most $-\int_F(w-m)K_x$ since $w\ge m$ on $E$. This gives \eqref{ret} without a
principal value assumption on $w$ at $x$. For $p\le p_S$, convexity gives
\[
 u(x)^p-t^{(n-2s)(p_S-p)}V^p\ge p V^{p-1}m+(1-t^{(n-2s)(p_S-p)})V^p.
\]
Under the sign assumption, this gives $pV^{p-1}m\le\cn mJ$. Division by $m<0$
reverses the inequality and proves \eqref{J}.
\end{proof}

\subsection{Comparison with variable radii}\label{variable}
We first restrict the centres to a bounded set. The pure power
case will be used in Section~\ref{signed}.

\begin{prop}\label{boundedcentres}
Let $M>0$, $1<p\le p_S$, and $0<q\le Q$. Then every nonnegative
solution of \eqref{eq} is identically zero. The same conclusion
holds for the pure power equation ($M=0$) whenever $1<p<p_S$.
\end{prop}

\begin{proof}
We treat both cases together. Suppose $u\not\equiv0$. By
Section~\ref{tests}, $u>0$, and $(-\Delta)^su\ge0$ since $M\ge0$.
For $R>1/2$, set
\[
 \la_R(a)=R-\tfrac12\sqrt{1+|a|^2},\qquad |a|<\sqrt{4R^2-1}.
\]
On this set, $\la_R>0$ and $|D\la_R|\le1/2$. For bounded $R$, the
centres $a$ and the inverse points $y$ lie in a fixed compact set.
If the infimum of $u(x)-V$ over all admissible pairs $(a,x)$ for
a given $R$ is negative, it is attained. Indeed, $V\to0$ as
$|x-a|\to\infty$, or as $\la_R(a)\to0$ with $|x-a|$ bounded away
from zero. If $|x-a|-\la_R(a)\to0$, then
$|x-y|\le2(|x-a|-\la_R(a))\to0$ and $V\le u(y)$, so the lower
limit of $u(x)-V$ is nonnegative.

\noindent\textbf{Step 1.} At any such negative minimum, write $\la=\la_R(a)$. All estimates
below are uniform for $R$ in a bounded interval. The gradient
contribution in \eqref{ret} vanishes for $M=0$ and is nonnegative
by \eqref{ratio} for $M>0$. Hence, \eqref{J} bounds $J$ from above,
since $V\le C t^{n-2s}$.

Since the centres stay bounded, Lemma~\ref{mass} gives
$c(1+|x-a|)^{2s-n}\le u(x)<V$, whence $c\le t(1+|x-a|)=t+\la$. Thus, if $\la\to0$, then $t$ stays away
from zero and $|x-a|\le C\la$. This contradicts
$J\ge |B_\la|(|x-a|+\la)^{-n-2s}\ge c\la^{-2s}$.
Also, when $h=|x-a|-\la\le\la$, integration over
$B_{h/2}(a+(\la-h/2)e)$ gives $J\ge c h^{-2s}$.
Consequently, both $\la$ and $h$ stay away from zero, and $t\le t_0<1$.

\noindent\textbf{Step 2.}
For fixed $u$ and parameters, we claim that $u(x)/V\le1-c$ at every
negative minimum, with $c>0$ uniform for bounded $R$. Take
$F=\varnothing$ in \eqref{ret}, so its right-hand side is $\cn mJ<0$.
If $p<p_S$, we obtain
\[
 \left(\frac{u(x)}{V}\right)^p
 < t^{(n-2s)(p_S-p)}\le t_0^{(n-2s)(p_S-p)}<1.
\]
If $p=p_S$, then $M>0$ and $0<q\le Q$. By \eqref{ratio},
\[
 \frac{t^{n+2s}|D\chi(y)|^q}{|D\phi(x)|^q}
 \le \left(\frac{t_0+1/2}{1+t_0/2}\right)^q<1.
\]
Since $\la$ is bounded above, \eqref{grad} gives
$|D\phi(x)|\ge (n-2s)tV/(6\la)\ge c tV$. Using $V\le Ct^{n-2s}$
and $q-p_S<0$, we find
\[
 \frac{|D\phi(x)|^q}{V^{p_S}}\ge c t^q V^{q-p_S}
 \ge c' t^{(n+1-2s)(q-Q)}\ge c'.
\]
Thus, \eqref{ret} and convexity give
$p_S(1-u(x)/V)\ge 1-(u(x)/V)^{p_S}>cM$.
This proves the claim even at $q=Q$.

\noindent\textbf{Step 3.}
Since $\la_R(a)\le R-1/2$, Step~1 gives comparison for $R$ near
$1/2$. If comparison ever fails, let $R_*$ be the infimum of
the violating parameters. Comparison holds at $R_*$ by continuity
for each admissible pair. Choose $R_j\downarrow R_*$ at which
comparison fails and let $(a_j,x_j)$ realize the negative minimum
for $R_j$. Write $\la_j=\la_{R_j}(a_j)$ and define $y_j,V_j$ as
in Section~\ref{inverse}. Keeping $a_j,x_j$ fixed, replace $\la_j$ by
$\la'_j=\la_{R_*}(a_j)=\la_j-(R_j-R_*)$. By Step~1, $\la'_j>0$
for large $j$ and $\la'_j/\la_j\to1$. The new inverse point
satisfies $|y'_j-y_j|\le2(R_j-R_*)$. Comparison at $R_*$ gives
\[
 \frac{u(x_j)}{V_j}\ge
 \left(\frac{\la'_j}{\la_j}\right)^{n-2s}
 \frac{u(y'_j)}{u(y_j)}\longrightarrow1,
\]
since $u$ is positive and uniformly continuous on a compact set
containing all the inner points. This contradicts Step~2.

Every sphere occurs in this family by taking
$R=\la+\tfrac12\sqrt{1+|a|^2}$. For $X\ne Y$, choose
$a=Y-\ell(X-Y)/|X-Y|$ and $\la^2=\ell(\ell+|X-Y|)$ with $\ell>0$.
Then $I(X)=Y$, so comparison gives
$u(X)\ge (\ell/(\ell+|X-Y|))^{(n-2s)/2}u(Y)$. Letting $\ell\to\infty$
and interchanging $X,Y$ yields $u(X)=u(Y)$. A positive constant
contradicts \eqref{eq}.

For $M=0$, the above argument remains valid whenever $1<p<p_S$,
since the strict positivity of $M$ is used only in the critical
case $p=p_S$ in Step~2.
\end{proof}

\subsection{Compactness of translates}\label{translates}
For $p_{Se}<p\le p_S$ and $Q<q\le p_S$, \eqref{balance} gives $q>q_s(p)$,
so \eqref{D} bounds every positive solution with $M>0$. If also
$q\le2s$, then $2s>1$ and $q>1$, since
\[
 Q-2s=\frac{(n-2s)(1-2s)+2s}{n+1-2s},\qquad
 Q-1=\frac{4s-1}{n+1-2s}.
\]

\begin{lemma}\label{relative}
Let $M>0$, $p_{Se}<p\le p_S$, and $Q<q\le p_S$. If $u$ is a positive solution of
\eqref{eq}, then there is $c>0$, independent of $X,Y$, such that
\begin{equation}\label{H}
 u(X)\ge c\,u(Y)(1+|X-Y|)^{2s-n}.
\end{equation}
The family $\{u(\cdot+a):a\in\R^n\}$ is equicontinuous.
\end{lemma}
\begin{proof}
Start at $Y$. At a point $z$ of height $A=u(z)$, choose
$R=h(u(Y)/A)^{1/n}$, so that $AR^n=h^n u(Y)$. If possible, move to
a point of $B_{KR}(z)$ of height greater than $(1+\delta)A$.
For fixed $K,h,\delta>0$, the process stops since $u$ is bounded.
The final point satisfies
$|z-Y|\le Kh\sum_{i\ge0}(1+\delta)^{-i/n}$, independently of $Y$.
There $f(\xi)=u(z+R\xi)/A$ satisfies $f(0)=1$, $f\le1+\delta$
on $B_K$, and the equation in Lemma~\ref{peak} with
\[
 b=R^{2s} A^{p-1},\qquad B=M R^{2s-q}A^{q-1}.
\]
Choose $K\ge4$ large and then $0<h\le1$ small so that
$K^{-2s}+h^{2s}\|u\|_\infty^{p-1}<\eta_0/2$. If $q\le2s$, then
$q>1$ and $B\le M\|u\|_\infty^{q-1}$ since $R\le h\le1$.
If $q>2s$, fix $0<\gamma<1-2s/q$ and apply Lemma~\ref{peak}(a)
with $L=1/2$. In either case, unless $f\ge1/2$ on $B_1$, we have
$B\le C$ with $C$ independent of $Y$ and $\delta$. Choose
$\delta\in(0,1)$ so that $\delta+C\delta^q\le\eta_0/2$.
By \eqref{masslocal} at unit scale or the pointwise lower bound,
\[
 \int_{B_R(z)}u\ge |B_1| A R^n/2=|B_1| h^n u(Y)/2 .
\]
Take $R_0$ from Lemma~\ref{mass}. For $|X-Y|\le R_0$, a ball
about $X$ of fixed radius independent of $X,Y$ contains $B_R(z)$.
The mean estimate in \eqref{tail} thus gives
$\inf_{B_{R_0}(Y)}u\ge c u(Y)$. The lower bound in
Lemma~\ref{mass} for $u(Y+\cdot)$ gives \eqref{H}.

If $q>2s$, fix $x$ and minimize $u(y)+L|x-y|^\gamma$ as in
Lemma~\ref{peak}(a). At a minimizer $y\ne x$, we would have
$L|x-y|^\gamma\le \|u\|_\infty$ and
$M(L\gamma)^q\le C \|u\|_\infty|x-y|^{(1-\gamma)q-2s}$.
Since $(1-\gamma)q>2s$, this is impossible for $L$ large
independently of $x$. Thus, $u(x)-u(y)\le L|x-y|^\gamma$ for all $y$.

If $1<q\le2s$, apply Lemma~\ref{localmod} at $x$. The integral in
its hypothesis is bounded by $\|u\|_\infty|\Sph^{n-1}|4^{2s}/(2s)$,
independently of $x$. In both cases, we conclude by interchanging
$x$ and $y$.
\end{proof}

\subsection{Comparison at a fixed radius}\label{fixed}
Fixing the radius gives the required gradient sign up to $q=p_S$
by \eqref{fixedratio}. The centres can now escape to infinity,
so we use Lemma~\ref{relative} to recover a minimizing pair.

\begin{prop}\label{largeq}
If $M>0$, $p_{Se}<p\le p_S$, and $Q<q\le p_S$, then every nonnegative solution
of \eqref{eq} is identically zero.
\end{prop}
\begin{proof}
Suppose that $u$ is a nonzero solution. Then $u$ is positive and
bounded.

\proofstep{1}{Attainment after translation}
Fix $\la>0$. For $X\ne Y$, the relation
$|X-Y|=\la(t^{-1}-t)$ determines
\[
 t=\theta_\la(|X-Y|),\qquad
 \theta_\la(h)=\frac{2\la}{\sqrt{h^2+4\la^2}+h}
 =\exp\{-\arsinh(h/(2\la))\}.
\]
The sphere with centre $a=(Y-t^2X)/(1-t^2)$ and radius $\la$
inverts the exterior point $X$ to $Y$. Thus, comparison for all
centres is equivalent to $m(\la)\ge0$, where
\[
 m(\la)=\inf_{X\ne Y}\big(u(X)-\theta_\la(|X-Y|)^{n-2s} u(Y)\big).
\]

Suppose $m(\la)<0$. Along a minimizing sequence,
$t^{n-2s}u(Y)\ge |m(\la)|/2$ eventually. Since $u\le \|u\|_\infty$,
$t$ stays away from zero and $|X-a|=\la/t$ stays bounded.
Also, $|X-a|-\la$ stays away from zero. Otherwise, along a
subsequence $|X-Y|\to0$ and $t\to1$, contradicting
$m(\la)<0$ by Lemma~\ref{relative}. Both bounds may depend
on $\la$ and $|m(\la)|$.

Translate each centre to the origin. By Lemma~\ref{relative}
we may pass to a subsequence along which the translated points
converge to an exterior point $x$ and its inverse $y$, and the
translates of $u$ converge locally uniformly to $\widetilde u$.
The bound by $\|u\|_\infty$ gives convergence in $L^1_{2s}$ as well.
By Lemma~\ref{stability}, $\widetilde u$ solves \eqref{eq}. Since
$\widetilde u(x)-(\la/|x|)^{n-2s}\widetilde u(y)=m(\la)<0$,
we have $\widetilde u\not\equiv0$, hence $\widetilde u>0$.

For every $\la'>0$ and every $X\ne Y$, each translate satisfies
the inequality defining the lower bound $m(\la')$. Hence,
\[
 \widetilde u(X)-\theta_{\la'}(|X-Y|)^{n-2s}\widetilde u(Y)\ge m(\la').
\]
Thus, $(x,y)$ is a minimizing pair for $\widetilde u$ at radius $\la$.
The limit inherits comparison at every radius where it holds for $u$,
as well as \eqref{H} with the same constant.

\proofstep{2}{Comparison for small radii}
At the minimum found in Step~1, set $t=\la/|x|$ and
$V=t^{n-2s}\widetilde u(y)$. By \eqref{fixedratio} and Lemma~\ref{retain},
\begin{equation}\label{key}
 \widetilde u(x)^p-t^{(n-2s)(p_S-p)}V^p
 +M|D\phi(x)|^q(1-t^{(n-2s)(p_S-q)})\le\cn m(\la)J<0 .
\end{equation}
By \eqref{J}, $\cn J\le p\|u\|_\infty^{p-1}$. On the other hand,
$\widetilde u(x)<V$ and \eqref{H} imply
$c^{1/(n-2s)}\le t(1+|x-y|)\le t+\la$.
For small $\la$, this bounds $t$ away from zero independently of
$|m(\la)|$. Hence, $|x|\le C\la$ and
$J\ge |B_\la|(|x|+\la)^{-n-2s}\ge c'\la^{-2s}$,
a contradiction for $\la$ small. On any compact subinterval of
$(0,\infty)$, the upper bound on $J$ also keeps $|x|-\la$ away
from zero by the interior ball estimate in the proof of
Proposition~\ref{boundedcentres}. Thus, $t\le t_0<1$ on such
an interval whenever $m(\la)<0$.

\proofstep{3}{The first possible loss of comparison}
Suppose $\{\la:m(\la)<0\}$ is nonempty and denote its infimum
by $\la_*>0$. Comparison holds at $\la_*$ by continuity in $\la$
for each fixed pair. Take $\la_j\downarrow\la_*$ with $m(\la_j)<0$.
By Step~1, there is a limit of translates $\widetilde u_j$ attaining
$m(\la_j)$ at a pair $x_j,y_j$ with centre zero. Set
$t_j=\la_j/|x_j|$ and $V_j=t_j^{n-2s}\widetilde u_j(y_j)$.
Since $\widetilde u_j$ satisfies comparison at $\la_*$ for
\emph{all} centres, we can keep $x_j,y_j$ fixed and change the
centre to obtain
\begin{equation}\label{close}
 1>\eta_j:=\frac{\widetilde u_j(x_j)}{V_j}
 \ge\left(\frac{\theta_{\la_*}(|x_j-y_j|)}
 {\theta_{\la_j}(|x_j-y_j|)}\right)^{n-2s}
 \ge(\la_*/\la_j)^{n-2s}\longrightarrow1 .
\end{equation}
Here $\theta_\la(h)/\la$ decreases with $\la$ for fixed $h$.
In particular, $\eta_j\to1$ even if $\widetilde u_j(y_j)\to0$.
If $p<p_S$, divide \eqref{key} by $V_j^p$. Since $t_j\le t_0<1$
and the gradient term is nonnegative, the lower limit of the
left-hand side is at least $1-t_0^{(n-2s)(p_S-p)}>0$.
This contradicts \eqref{key}.

\proofstep{4}{Normalization at the inner point}
It remains to consider $p=p_S$. The normalized power difference in
Step~3 tends to zero, and at $q=p_S$ the gradient difference vanishes.
To use the integral retained in \eqref{ret}, we first normalize at $y_j$.
Set $A_j=\widetilde u_j(y_j)$, $v_j=\widetilde u_j/A_j$ and
$\mu_j=m(\la_j)/A_j=t_j^{n-2s}(\eta_j-1)$. By \eqref{close},
$\mu_j\to0$. Since $|y_j|\le\la_j$ and $t_j\le t_0<1$, we may
assume that $A_j\to A\in[0,\|u\|_\infty]$, $y_j\to y_\infty$ and either
$x_j\to x_\infty$ with $|x_\infty|>\la_*$ or $|x_j|\to\infty$.
Applying comparison at $\la_*$ to $(X,Y)$ and $(Y,X)$ gives
\begin{equation}\label{log}
 |\log v_j(X)-\log v_j(Y)|
 \le (n-2s)\,\arsinh\frac{|X-Y|}{2\la_*}\le\frac{n-2s}{2\la_*}|X-Y|.
\end{equation}
Since $v_j(y_j)=1$ and $(y_j)$ is bounded, the functions
$\log v_j$ are uniformly bounded on compact sets. By \eqref{log}, a subsequence of
$v_j$ converges locally uniformly to a positive function $v$.
If $A=0$, we may lose the global upper bound. However,
$(-\Delta)^s v_j\ge0$ and $v_j(0)$ stays bounded, so \eqref{tail} gives
\[
 \sup_j\int_{|z|>T} v_j(z)|z|^{-n-2s}\,dz\le C T^{-2s}.
\]
By Fatou's lemma, the same estimate holds for $v$. Thus,
$v_j\to v$ in $L^1_{2s}$, and $v$ inherits comparison at $\la_*$
for every centre.

\proofstep{5}{Inversion symmetry of the limit}
Set $W_j=v_j-(v_j)_{0,\la_j}$ and use the kernel $K_{x_j}$ for
the sphere $(0,\la_j)$. Fix a compact set $F\subset\{|z|>\la_*\}$
excluding $x_\infty$ if the latter is finite. For large $j$,
$F$ lies outside $B_{\la_j}$ and stays away from $x_j$.
Apply \eqref{ret} to $\widetilde u_j$ and multiply by
$|x_j|^{n+2s}/A_j$. Dropping the nonnegative gradient difference
on the left and the negative term $\cn m(\la_j)J$ on the right gives
\begin{equation}\label{massdefect}
 0\le\cn\int_F(W_j-\mu_j)\,|x_j|^{n+2s} K_{x_j}(z)\,dz
 \le\la_j^{n+2s} A_j^{p_S-1}(1-\eta_j^{p_S})\longrightarrow0 .
\end{equation}
Indeed, $(n-2s)p_S=n+2s$ gives
$|x_j|^{n+2s}V_j^{p_S}/A_j=\la_j^{n+2s}A_j^{p_S-1}$.
Thus, \eqref{close} suffices even if $A_j\to0$ or $|x_j|\to\infty$.
Writing $I_j$ for inversion in $(0,\la_j)$, we have uniformly on $F$
\[
 \begin{aligned}
 |x_j|^{n+2s} K_{x_j}(z)
 =\left(\frac{|x_j|}{|x_j-z|}\right)^{n+2s}-
 \left(\frac{\la_j}{|z|}\frac{|x_j|}{|x_j-I_j(z)|}\right)^{n+2s}\longrightarrow
 \begin{cases}
 |x_\infty|^{n+2s} K_{x_\infty}(z),&x_j\to x_\infty,\\
 1-(\la_*/|z|)^{n+2s},&|x_j|\to\infty .
 \end{cases}
 \end{aligned}
\]
Both limits are positive, the first by Lemma~\ref{retain}
and the second since $|z|>\la_*$. In the second case, uniform
convergence follows from the boundedness of $F$ and $I_j(F)$. Since
$W_j-\mu_j\ge0$ converges uniformly on $F$ to $v-v_{0,\la_*}$,
\eqref{massdefect} gives $v=v_{0,\la_*}$ on every closed ball
contained in the indicated open set. Continuity gives equality
throughout the exterior.

\proofstep{6}{Identification of the profile and the limiting equation}
Fix $|X|>\la_*$. Equality for the sphere centred at zero and
comparison for every other centre at radius $\la_*$ give a joint
minimum with $m=0$ and $b=0$. Lemma~\ref{contactslem} therefore
applies before we pass to the limit in the equation.
The lower test $\phi$ touches $v$ at $X$. By Step~5, the Kelvin
transform $\psi$ of the upper test touches $v_{0,\la_*}=v$ from
above there. Since $D\phi(X)=D\psi(X)$, the two tests give
differentiability at $X$ and \eqref{grad} yields
\[
 D\log v(X)=-\frac{(n-2s)X}{\la_*^2+|X|^2}.
\]
Since $n\ge2$, the exterior is connected. Integration there,
followed by inversion and continuity at the origin, gives
\[
 \frac{v(X)}{v(0)}=\frac{U(X/\la_*)}{U(0)}\qquad(X\in\R^n).
\]
Since $U$ solves \eqref{pure} with $p=p_S$, scaling gives
\begin{equation}\label{profileeq}
 \frac{(-\Delta)^s v}{v^{p_S}}
 =\la_*^{-2s}\left(\frac{U(0)}{v(0)}\right)^{p_S-1}>0 .
\end{equation}

We have
\[
 (-\Delta)^s v_j=A_j^{p_S-1}v_j^{p_S}+B_j|Dv_j|^q,\qquad B_j=M A_j^{q-1}.
\]
We first bound $B_j$ without assuming that $A>0$. Fix $X\ne0$
and $\rho>0$ with $2\rho<|X|$. Set $\phi(z)=v(z)-|z-X|^4$
and minimize $v_j-\phi$ on $\overline B_{2\rho}(X)$ at $X_j$.
Since $v-\phi$ has a unique minimum there, $X_j\to X$.
For large $j$, the shift $\phi_j=\phi+v_j(X_j)-\phi(X_j)$
touches $v_j$ from below on $B_\rho(X_j)\subset B_{2\rho}(X)$.
By the supersolution inequality and $v_j\ge0$,
\[
 B_j|D\phi(X_j)|^q\le(-\Delta)^s (v_j)_{\phi_j,\rho}(X_j)
 \le C\rho^{2-2s}\|D^2\phi\|_{L^\infty(B_{2\rho}(X))}
      +C\rho^{-2s}v_j(X_j).
\]
Since $D\phi(X_j)\to Dv(X)\ne0$ and $v_j(X_j)\to v(X)$,
the estimate bounds $B_j$ independently of $j$. In particular,
if $q<1$, then $A_j\to0$ would force $B_j=M A_j^{q-1}\to\infty$.
Thus, $A>0$ in this case.

Passing to a subsequence, let $B_j\to B$. By Lemma~\ref{stability}
and the smoothness of $v$,
\[
 \frac{(-\Delta)^s v}{v^{p_S}}=A^{p_S-1}+B\frac{|Dv|^q}{v^{p_S}}
\]
pointwise. At zero, $Dv(0)=0$, so \eqref{profileeq} gives
$A^{p_S-1}>0$. Hence, $B=MA^{q-1}>0$. At every $X\ne0$ the last
term is strictly positive, contradicting the constancy in
\eqref{profileeq}.

Thus, $m(\la)\ge0$ for all $\la>0$. As $\la\to\infty$,
$\theta_\la(|X-Y|)\to1$, so $u(X)\ge u(Y)$ for all $X\ne Y$.
Hence, $u$ is a positive constant, contradicting \eqref{eq}.
\end{proof}

\begin{proof}[Proof of Theorem~\ref{main}(i)]
Corollary~\ref{serrin} covers $1<p\le p_{Se}$. For $p_{Se}<p\le p_S$,
Propositions~\ref{boundedcentres} and~\ref{largeq} cover
$0<q\le Q$ and $Q<q\le p_S$, respectively.
\end{proof}

\section{The linearized equation at the critical bubble}\label{projection}

The factor $p_S-q$ in \eqref{fixedratio} reappears as $q-p_S$ in the
projection onto the dilation mode. Its sign determines the direction
of the branch in Theorem~\ref{main}(ii). Dipierro, Medina, Peral, and Valdinoci \cite{DMPV} used Lyapunov--Schmidt
reduction for the perturbation $\eps h(x)(\max\{u,0\})^a$, $0<a<p_S$,
$n>4s$, with $h$ continuous, compactly supported, and positive somewhere.
In their first existence theorem, they also assumed $h\ge0$ for $a\le 2s/(n-2s)$.
Here we vary the power and add a gradient source for all $n\ge2$.
In Sections~\ref{projection} and~\ref{construction}, we fix $q>p_S$,
write $T_0f=G_0*f$ with $G_0$ from Section~\ref{powers}, and integrate over
$\R^n$ unless otherwise indicated.

\subsection{The two projections and the radial kernel}
For the critical bubble $U$ in \eqref{bubble}, set
\[
 Z=\frac{n-2s}{2}U+x\cdot DU,\qquad W=p_S U^{p_S-1},\qquad
 G=\int ZU^{p_S}\log U,\qquad K=\int Z|DU|^q .
\]
At $p=p_S-\delta$, we impose $u_\delta(0)=U(0)$ to remove $Z$ from
the radial kernel and use the gradient coefficient to cancel the
projection of the source onto $Z$.

\begin{lemma}\label{projectlemma}
The two projections are given by
\begin{equation}\label{G}
 G=\frac{n}{(p_S+1)^2}\int_{\R^n}U^{p_S+1}>0 .
\end{equation}
\begin{equation}\label{K}
 K=\frac{(n-2s)^2(q-p_S)}{2\big(n-2s+(n+2-2s)q\big)}
       \int U|DU|^q>0 .
\end{equation}
If $\int U|f|<\infty$ and $v$ is bounded, then we have
\begin{equation}\label{proj}
 \int WZ\,T_0 f=\int Zf,\qquad \int WZ\big(v-T_0(Wv)\big)=0 .
\end{equation}
In particular, if $v$ is bounded and radial and
\[
 v=T_0(Wv+\tau|DU|^q),\qquad v(0)=0,
\]
then $v=0$ and $\tau=0$.
\end{lemma}

\begin{proof}
\noindent\textbf{Step 1.}
Since $(n-2s)/2=n/(p_S+1)$, integrating the divergence of $xU^{\beta+1}$ gives
\[
 \int ZU^\beta=\left(\frac{n}{p_S+1}-\frac{n}{\beta+1}\right)\int U^{\beta+1}
\]
for $\beta$ near $p_S$. Since $(n-2s)(p_S+1)=2n$, the boundary term vanishes and
differentiation under the integral is justified by an integrable power times
$1+\log(1+|x|^2)$. Differentiating at $\beta=p_S$ gives \eqref{G}. Set $t=r^2/(1+r^2)$. Then $Z/U=(n-2s)(1/2-t)$ and
$|DU|=(n-2s)rU/(1+r^2)$. Thus, $U|DU|^q r^{n-1}\,dr$ is proportional to
\[
 t^{(n+q)/2-1}(1-t)^{((n+1-2s)q-2s)/2-1}\,dt .
\]
Both parameters are positive since $(n+1-2s)q>2s$ for $q\ge p_S$.
By $\mathrm B(a+1,b)/\mathrm B(a,b)=a/(a+b)$, the mean of $t$ is
$(n+q)/(n-2s+(n+2-2s)q)$. This gives \eqref{K} for $q>p_S$ and $K=0$ at $q=p_S$.

\noindent\textbf{Step 2.}
The potential $T_0(U^{p_S})$ is smooth by differentiation of the density and tends to
zero at infinity. Its fractional Laplacian is $U^{p_S}$ by the fundamental solution
identity, first for truncated smooth data and then by uniform and $L^1$
approximation. Since $(-\Delta)^s U=U^{p_S}$, the maximum principle
applied to the difference gives
$U=T_0(U^{p_S})$. By scaling, the same identity holds for $\la^{(n-2s)/2}U(\la x)$.
For $1/2\le\la\le2$ the derivative of its $p_S$th power is bounded by $CU^{p_S}$, so
differentiation at $\la=1$ gives $Z=T_0(WZ)$.

We use the bubble nondegeneracy theorem of D\'avila, del Pino and Sire
\cite[Theorem~1.1]{DPS}. Their Riesz potential inverts the same Fourier multiplier
$|\xi|^{2s}$. For bounded $v$, the potential $T_0(Wv)$ is well defined since
$W=O(|x|^{-4s})$ at infinity. The equation $v=T_0(Wv)$ is precisely the integral equation
treated in the proof of their theorem. The solution space is spanned by $Z$ and the translation
derivatives. Only multiples of $Z$ are radial.

By Tonelli's theorem and $T_0(U^{p_S})=U$,
$\int U^{p_S} T_0|f|=\int U|f|<\infty$. Thus, $T_0 f$ is defined
almost everywhere, and $W|Z|\le CU^{p_S}$ justifies the interchange
of integrals in \eqref{proj}. Both identities follow from the
symmetry of $G_0$ and $T_0(WZ)=Z$, since $UW$ is integrable
and we may take $f=Wv$ for bounded $v$.
Pairing $v-T_0(Wv)=\tau T_0(|DU|^q)$ with $WZ$ now gives $\tau K=0$.
Thus, $\tau=0$ by \eqref{K}, and $v$ is a multiple of $Z$. Since
$Z(0)\ne0$ and $v(0)=0$, this multiple vanishes.
\end{proof}

\subsection{Weighted estimates for the regularized inverse}\label{inv}
When $2s\le1$, $|DG_0|$ is not locally integrable. We regularize
the inverse to construct the profiles, but use the equation to
control their gradients uniformly as $\eps\downarrow0$.
The projection \eqref{proj} always uses the unregularized operator.

Fix $\eta$ with $0<4\eta<\min\{2s,2-2s,1\}$. We work with continuous radial
functions having finite norms as specified below.
\[
 \begin{aligned}
 \Nor h&=\sup_x(1+|x|^2)^{(n-2s)/2}|h(x)|,\\
 \X h&=\Nor h+\sup_x(1+|x|^2)^{(n+1-2s)/2}|Dh(x)|,\\
 \Y f&=\sup_x(1+|x|^2)^{(n+\eta)/2}|f(x)| .
 \end{aligned}
\]
These norms define Banach spaces $X_0,X,Y$, respectively, with $C^1$ regularity
required in $X$. For a nonradial function, we use $\Y{\cdot}$ only for the weighted
supremum above. Unless otherwise indicated, constants may depend on $n,s,q,\eta$
but are independent of $\eps$. The data used for compactness in $X$ have a
decomposition
\begin{equation}\label{split}
 f=f_0+f_1,\qquad
 \Y{f_0}+\sup(1+|x|^2)^{(n+\eta+1)/2}|Df_0|+\sup(1+|x|^2)^{(n+\eta+1)/2}|f_1|<\infty
\end{equation}
with $f$ radial, $f_0\in C^1$ and $f_1$ continuous. We will use $f_0$ for the
power term and $f_1$ for the gradient term.

For $0\le\eps\le1$, define
\[
 L_\eps=(-\Delta)^s-\eps\Delta,\qquad
 \widehat{G_\eps}(\xi)=\frac{1}{|\xi|^{2s}+\eps|\xi|^2},\qquad
 T_\eps f=G_\eps*f .
\]
\Needspace{15\baselineskip}
\begin{lemma}\label{kernel}
The operators $T_\eps$ have the following compactness properties.
\par\smallskip\noindent{\upshape (i) Values, uniformly for $0\le\eps\le1$.}
The set $\{T_\eps f:0\le\eps\le1,\ \Y f\le1\}$ is relatively compact in $X_0$, and
$\|T_\eps-T_0\|_{Y\to X_0}\to0$ as $\eps\downarrow0$. For $\Y f\le1$ and $|x|\ge2$,
\begin{equation}\label{far}
 \left|T_\eps f(x)-G_0(x)\int f\right|\le C |x|^{2s-n-\eta}.
\end{equation}
\noindent{\upshape (ii) First derivatives, for each fixed $0<\eps\le1$.}
For this $\eps$, the potentials $T_\eps f$ with a decomposition of size at most
one in \eqref{split} form a relatively compact subset of $X$. For these data and
$|x|\ge2$,
\begin{equation}\label{fard}
 \left|D T_\eps f(x)-D G_0(x)\int f\right|\le C_\eps |x|^{2s-n-1-\eta}.
\end{equation}
In particular, $\X{T_\eps f}\le C_\eps$ for these data. The constant in
\eqref{fard} and the modulus of continuity of the derivatives may depend on
$\eps$.
\end{lemma}
\begin{proof}
\noindent\textbf{Step 1.} \emph{Bounds for the kernels.}
Use a smooth dyadic partition in Fourier space on annuli $|\xi|\asymp 2^m$,
$m\in\mathbb Z$. The multiplier is locally integrable since $n>2s$, so these
pieces sum to it in tempered distributions. For a derivative of order $j$, the
inverse transform of each piece is bounded by
\begin{equation}\label{dyad}
 C_{j,L}\frac{2^{m(n+j-2s)}}{1+\eps 2^{m(2-2s)}}(1+2^m|x|)^{-L}.
\end{equation}
Indeed, on a fixed annulus the rescaled symbol contains
$|\zeta|^{-2s}(1+A|\zeta|^{2-2s})^{-1}$, where $A=\eps 2^{m(2-2s)}$.
Every fixed number of derivatives of this expression is bounded by $C/(1+A)$, and
those of its difference from the expression at $A=0$ are bounded by $CA/(1+A)$.
After integration by parts, sum on either side of $2^m|x|=1$ with $L>n+j+2-4s$.
Use $A/(1+A)\le\eps 2^{m(2-2s)}$ for the difference. This gives, off the origin,
\begin{equation}\label{kernbounds}
 |D^jG_\eps(x)|\le C_j |x|^{2s-n-j},\qquad
 |D^j(G_\eps-G_0)(x)|\le C_j\eps |x|^{2s-n-j-(2-2s)} .
\end{equation}
For fixed $\eps>0$ and $\max\{1,2s\}<\beta<2$, using
$(1+A)^{-1}\le A^{-(\beta-2s)/(2-2s)}$ in \eqref{dyad} gives
$|D^jG_\eps(x)|\le C_{\eps,j,\beta}|x|^{-n+\beta-j}$.
The low frequencies are summable locally in the uniform norm.
The high-frequency $L^1$ bounds $C2^{m(j-2s)}/(1+A)$ are summable
for $j=0$ at all viscosities and for $j=1$ at positive viscosity.
Hence, these sums represent the indicated distributions locally in
$L^1$, and $DT_\eps f=(DG_\eps)*f$ for $\eps>0$.

\proofstep{2}{Uniform asymptotics and compactness in $X_0$}
Let $\Y f\le1$ and $|x|\ge2$. Then
\[
 \int_{|z|>|x|/2}|f(z)|\,dz\le C|x|^{-\eta},\qquad
 \int_{|z|\le |x|/2}|z||f(z)|\,dz\le C|x|^{1-\eta}.
\]
On $|z|\le |x|/2$, subtract $G_0(x)$, use \eqref{kernbounds} and apply the mean
value theorem to $G_0$. This costs at most
$C |x|^{2s-n-(2-2s)}+C |x|^{2s-n-1}|x|^{1-\eta}$. On $|z|>|x|/2$ with $|x-z|\ge
|x|/4$, use the first mass bound. The remaining near integral is at most $C
|x|^{-n-\eta}\int_{|w|<|x|/4}|w|^{2s-n}\,dw$. This proves \eqref{far} since
$\eta<2-2s$.

Deleting balls of radius $b$ around two poles less than $b/2$ apart
costs $O(b^{2s})$. Using \eqref{kernbounds} for the gradient elsewhere
gives local equicontinuity. Pass to a subsequence along which the
potentials converge locally uniformly and the masses converge.
For $|x|>R\ge2$, \eqref{far} bounds the weighted difference by
$C|\int(f_j-f_l)|+CR^{-\eta}$, so the subsequence is Cauchy in $X_0$.

\proofstep{3}{Convergence in operator norm}
Near zero, the difference bound in \eqref{kernbounds} need not be
integrable. For $|w|<1$, use both bounds and
$1+|x-w|^2\asymp 1+|x|^2$. Outside, use $C\eps |w|^{2s-n}$ and the
convolution estimate of Step~2. Thus,
\[
 \|T_\eps-T_0\|_{Y\to X_0}
 \le C\left(\eps+\int_0^1 r^{2s-1}
 \min\{1,\eps r^{-(2-2s)}\}\,dr\right)\longrightarrow0 .
\]
Splitting at $\eps^{1/(2-2s)}$ gives the respective bounds
$C\eps^{s/(1-s)}$, $C\eps(1+|\log\eps|)$ and $C\eps$
for $2s<1$, $2s=1$ and $2s>1$.

\proofstep{4}{Compactness in $X$ for fixed $\eps>0$}
Assume the sum in \eqref{split} is at most one and $|x|\ge2$. For $|z|\le |x|/2$,
the first moment argument with $DG_\eps,DG_0$ gives error $O(|x|^{2s-n-1-\eta})$.
Away from this set and from $|x-z|<|x|/4$, use $C |x|^{2s-n-1}$ times the mass
tail. To treat the remaining part, insert a smooth cutoff supported on
$|x-z|<|x|/2$ and equal to one for $|x-z|\le |x|/4$, with derivative bounded by
$C/|x|$. For $f_0$, integrate by parts in $z$ so that the derivative falls on
$f_0$ or the cutoff. This costs at most
\[
 C |x|^{-n-\eta-1}\int_{|w|<|x|/2}|w|^{2s-n}\,dw\le C |x|^{2s-n-1-\eta}.
\]
For $f_1$, use the integrability of $DG_\eps$ near zero. The bound is
\[
 C |x|^{-n-\eta-1}\left(C_\eps+C\int_1^|x| t^{2s-2}\,dt\right)
 \le C'_\eps |x|^{2s-n-1-\eta}.
\]
This proves \eqref{fard}, including the logarithmic case $2s=1$.
For local equicontinuity of the derivatives, deleting balls of radius
$b$ costs $O_\eps(b^{\beta-1})$, and we use \eqref{kernbounds} with
$j=2$ elsewhere. Step~2 now applies with the weighted derivative
tail $C_\eps R^{-\eta}$. Here $\eps$ must be fixed before choosing $R$.

\end{proof}

\noindent\emph{Regularity for fixed $\eps>0$.}
To justify the differentiation of the regularized equation
in Section~\ref{viscbounds}, we record the following
regularity properties of $T_\eps$. Fix $\eps>0$ and let $f\in Y$. Then
$L_\eps T_\eps f=f$ in the sense of distributions.
This follows by Fourier transformation for smooth compactly
supported data and then by approximation both uniformly
and in $L^1$. By \eqref{dyad}, the $L^1$ norms of the
high-frequency kernel pieces of order $j$ are bounded by
$C_\eps 2^{m(j-2)}$. For $j=1$, summing the increments gives
a modulus of continuity of order
$|h|(1+|\log|h||)$. Hence,
$T_\eps f\in C^{1,\gamma}_{\loc}$ for every $0<\gamma<1$. If $f\in C^\gamma_{\loc}$, localization and the cancellation
of each high-frequency piece yield an additional factor
$2^{-m\gamma}$. Using \eqref{dyad} with $j=2,3$, we obtain
\[
C_\eps\sum_{m\ge0}2^{-m\gamma}\min\{1,2^m|h|\}
\le C_{\eps,\gamma}|h|^\gamma.
\]
Thus, $T_\eps f\in C^{2,\gamma'}_{\loc}$ for every
$0<\gamma'<\gamma$. If $f\in C^{1,\gamma}_{\loc}$,
differentiating the localized source gives
$T_\eps f\in C^{3,\gamma'}_{\loc}$.
The low-frequency and far-field contributions are smooth
by \eqref{dyad} and \eqref{kernbounds}, respectively.

\subsection{A uniform estimate with a small drift}\label{linear}
To compare two solutions without a uniform bound on $DT_\eps$,
we keep the drift from the gradient source in the operator.

\begin{lemma}\label{lin}
There are $0<r_0<1$ and $C>0$ with the following property. Let $0<\eps<r_0$, and
let a radial $C^2_{\loc}$ function $v\in X_0$ and a scalar $\tau$ solve
\begin{equation}\label{linEq}
 L_\eps v=a(x)v+b(x)\cdot Dv+\tau k(x)+f(x),\qquad v(0)=0 .
\end{equation}
Assume that $a,b,k$ are continuous, with $b$ vector-valued, and that
\begin{equation}\label{small}
 \sup(1+|x|^2)^{(2s+\eta)/2}|a-W|+\sup(1+|x|^2)^{2s}|b|+\Y{k-|DU|^q}\le r_0,\qquad f\in Y .
\end{equation}
Then $\Nor v+|\tau|\le C\Y f$.
\end{lemma}
\begin{proof}
If the assertion failed, we could take $r_0=1/j$, $C=j$ and divide each
counterexample by $\Nor{v_j}+|\tau_j|$. After extraction we would have
\[
 \eps_j\to0,\qquad \Nor{v_j}+|\tau_j|=1,\qquad
 \Y{f_j}\to0,\qquad \tau_j\to\tau ,
\]
with the left side of \eqref{small} tending to zero.

\medskip
\noindent\textbf{Step 1.} \emph{Equicontinuity of the normalized solutions.}
Suppose the family $(v_j)$ is not equicontinuous. Along a subsequence, there are
pairs at distances tending to zero for which the differences of the values are at
least $\beta>0$. For a fixed small $\rho>0$, maximize
\[
 v_j(x)-v_j(y)-|x-y|^2/(2\rho^2)
\]
over the whole space. For large $j$, its supremum exceeds $\beta/2$ and is attained
by decay. At a maximizing pair, we have $v_j(x)-v_j(y)>\beta/2$ and
$|x-y|\le2\rho$. The two gradients agree and have norm at most $2/\rho$. Common
translations show that
$v_j(x)-v_j(y)-v_j(x+h)+v_j(y+h)\ge0$ for every $h$, and $\Delta v_j(x)-\Delta
v_j(y)\le0$. For $R>0$, use only the jumps $|h|>R$. The truncated kernel
$H_R(h)=\mathbf 1_{\{|h|>R\}}|h|^{-n-2s}$ satisfies
\[
 \|H_R\|_1=\frac{|\Sph^{n-1}|}{2s} R^{-2s},\qquad
 |DH_R|(\R^n)=|\Sph^{n-1}|\left(1+\frac{n+2s}{1+2s}\right)R^{-1-2s}.
\]
The two terms in the variation come from the jump on the sphere and the radial
derivative outside it. Translating $H_R$ instead of $v_j$ in the tail integral
gives
\begin{equation}\label{osc}
 \tfrac12 c\beta R^{-2s}-C |x-y| R^{-2s-1}
 \le L_{\eps_j}v_j(x)-L_{\eps_j}v_j(y)
 \le C_1+4\|b_j\|_\infty/\rho .
\end{equation}
The error on the left uses $\|H_R(\cdot+x-y)-H_R\|_1\le |x-y|\,|DH_R|(\R^n)$. On
the right, all terms except the drift are uniformly bounded by \eqref{small} and
the normalization. Choose $R$ so that $c\beta R^{-2s}/2> C_1+2$, and then fix $\rho$
so that $2C\rho R^{-2s-1}<1$. Only now take $j$ large enough for the drift error
to be less than one. This contradicts \eqref{osc}. No modulus of continuity of the
drift is used.

\proofstep{2}{Convergence of the source in the weighted norm}
Extract a locally uniformly convergent subsequence with limit $v$, $\Nor v\le1$. Write
\[
 \mathcal P_j=L_{\eps_j}-b_j\cdot D,\qquad
 \mathcal P_j v_j=F_j:=a_jv_j+\tau_j k_j+f_j,\qquad
 F=Wv+\tau |DU|^q.
\]
Then $\Y{F_j-F}\to0$ in the weighted supremum norm, even if the individual
coefficients are nonradial. Indeed, $(a_j-W)v_j$ tends to zero in this norm by
\eqref{small}, and $(1+|x|^2)^{(n+\eta)/2}|Wv_j|\le C(1+|x|^2)^{-s+\eta/2}$
uniformly. Local convergence therefore suffices for $Wv_j$. The remaining terms
converge by \eqref{small} and the normalization. Also
$(1+|x|^2)^{(n+\eta)/2}|F|\to0$ at infinity since $2s>\eta$ and
$(n+1-2s)q>n+2s+1$.

\proofstep{3}{Comparison with smooth potentials and convergence in $X_0$}
Choose smooth compactly supported radial $F^{(m)}$ with $\Y{F^{(m)}-F}\to0$, using
the extra decay just proved. Set
\[
 m_\eta=(1+|x|^2)^{-(n+\eta)/2},\qquad \Psi=T_0m_\eta,\qquad V_m=T_0F^{(m)} .
\]
Both potentials are smooth, $\Psi>0$, $(-\Delta)^s\Psi=m_\eta$ and $(-\Delta)^s V_m=F^{(m)}$. For $i=0,1,2$,
\[
 |D^i\Psi|\le C(1+|x|^2)^{(2s-n-i)/2},\qquad |D^i V_m|\le C_m(1+|x|^2)^{(2s-n-i)/2}.
\]
For instance, fix a point $x$ with $|x|\ge2$. Split the convolution using a smooth
cutoff at distance comparable to $|x|$ and hold the cutoff scale fixed while
taking derivatives at $x$. In $|x-z|<|x|/2$, transfer the derivatives to the
density and cutoff. For $\Psi$, this costs at most
$C|x|^{-n-\eta-i}\int_{|w|<|x|/2}|w|^{2s-n}dw$. On $|x-z|\ge |x|/4$, differentiate
the kernel and use the $L^1$ norm of the density. The same argument applies to
$V_m$.

For either potential $V$, the error divided by $m_\eta$ is bounded by
\[
 \frac{|(\mathcal P_j-(-\Delta)^s)V|}{m_\eta}
 \le C_V\big(\eps_j(1+|x|^2)^{s-1+\eta/2}
           + |b_j|(1+|x|^2)^{(2s+\eta-1)/2}\big).
\]
The drift contribution is bounded by $C_V\sup_x(1+|x|^2)^{2s}|b_j(x)|$, since the
remaining exponent is $-(1+2s-\eta)/2<0$. Also $s-1+\eta/2<0$. Thus, $\mathcal
P_j\Psi\ge m_\eta/2$ for large $j$. For fixed $m$, we also have
\[
 |\mathcal P_j(v_j-V_m)|\le e_{jm}m_\eta,\qquad
 e_{jm}=\Y{F_j-F^{(m)}}+C_m\big(\eps_j+\sup(1+|x|^2)^{2s}|b_j|\big).
\]
Compare $v_j-V_m$ with $\pm 2(e_{jm}+\zeta)\Psi$ for $\zeta>0$. A positive excess
over the upper barrier attains its maximum because all functions tend to zero at
infinity. There the drift of the difference vanishes and both diffusion terms are
nonnegative, contradicting the strict inequality. The lower barrier follows by
changing signs. Letting $\zeta\downarrow0$ yields
\[
 \limsup_{j\to\infty}\Nor{v_j-V_m}
 \le 2\Nor{\Psi}\Y{F-F^{(m)}}.
\]
For fixed $m$, the error involving $\eps_j$ and $b_j$ tends to zero by
\eqref{small} and the choice of the sequence. Now let $m\to\infty$.
Lemma~\ref{kernel}(i) gives $\Nor{V_m-T_0F}\le C\Y{F^{(m)}-F}\to0$. We obtain
$v_j\to T_0F$ in $X_0$, hence $v=T_0(Wv+\tau |DU|^q)$.

\proofstep{4}{Exclusion of the kernel}
As $v$ is bounded and radial with $v(0)=0$, Lemma~\ref{projectlemma}
gives $v=0$ and $\tau=0$. This contradicts strong convergence and
$\Nor{v_j}+|\tau_j|=1$.
\end{proof}

\section{A radial branch below the Sobolev exponent}\label{construction}

We fix the value at the origin and let the gradient coefficient vary
with $\delta=p_S-p$. A final dilation will prescribe its value.

\begin{theorem}\label{branch}
For each $q>p_S$, there exist $0<\delta_0<p_S-p_{Se}$ and a family
$(h_\delta,t_\delta)_{0\le\delta\le\delta_0}$ with $(h_0,t_0)=(0,0)$
such that the following hold.
\par\smallskip\noindent\textup{(i)} For each $\delta\in[0,\delta_0]$, the function $u_\delta=U+h_\delta$
is a positive, radial, locally Lipschitz viscosity solution of
\begin{equation}\label{br}
 (-\Delta)^s u_\delta=u_\delta^{p_S-\delta}+t_\delta|Du_\delta|^q
 \quad\text{in }\R^n
\end{equation}
with $u_\delta(0)=U(0)$ and $0<\lim_{r\to\infty}r^{n-2s}u_\delta(r)<\infty$.
\par\smallskip\noindent\textup{(ii)} The map $\delta\mapsto(h_\delta,t_\delta)$ is Lipschitz
from $[0,\delta_0]$ into $X_0\times\R$. Moreover,
\begin{equation}\label{rate}
 \begin{aligned}
 &\Nor{h_\delta}+\operatorname*{ess\,sup}_{x\in\R^n}
 (1+|x|^2)^{(n+1-2s)/2}|Dh_\delta(x)|\le C\delta,\\
 &t_\delta=(G/K)\delta+O(\delta^2),\qquad G,K>0 .
 \end{aligned}
\end{equation}
We may choose $\delta_0$ so that $t_\delta>0$ for $0<\delta\le\delta_0$.
\end{theorem}

\subsection{Uniform estimates for the regularized problem}\label{viscbounds}
Set $p=p_S-\delta$ and $u=U+h$. Consider $\X h+|t|\le r_1$ and
$0\le\delta\le r_1$, where $r_1>0$ is small enough that $u\ge U/2$,
$p>p_{Se}$ and $(n-2s)(p_S-r_1)>n+3\eta$. Since $q>p_S$, we have
$(n+1-2s)q>n+2s+p_S$ and $(n+1-2s)(q-1)>4s$. Set
\[
 \mathcal R(h,t,\delta)=u^p-U^{p_S}-W h+t(|Du|^q-|DU|^q).
\]
For $0<\eps<r_0$ and $0\le\theta\le1$, consider the homotopy
\begin{equation}\label{hom}
 h=T_\eps F,\qquad
 F=W h+t |DU|^q+\theta\mathcal R(h,t,\delta),\qquad h(0)=0 .
\end{equation}
We regularize the equation for $h$ alone. Thus, at $\theta=1$,
the equation for $u$ contains the additional term $-\eps\Delta U$
on the right.

To apply Lemma~\ref{kernel}(ii), write $F=f_0+f_1$ with
\[
 f_0=(1-\theta)Wh+\theta(u^p-U^{p_S}),\qquad
 f_1=t\big((1-\theta)|DU|^q+\theta |Du|^q\big).
\]
Since $u$ is comparable to $U$ and $|Du|\le C(1+|x|^2)^{(2s-n-1)/2}$,
we have $|f_0|+\sqrt{1+|x|^2}|Df_0|\le C(1+|x|^2)^{-(n+3\eta)/2}$
and $|f_1|\le C|t|(1+|x|^2)^{-(n+1-2s)q/2}$. By the chain rule,
these data depend continuously on $(h,t)$ in the norms of \eqref{split}.

For a solution of \eqref{hom} at fixed $\eps>0$, Section~\ref{inv} gives
$h\in C^{1,\gamma}_{\loc}$.
Thus, $F$ is locally H\"older continuous and $h\in C^{2,\gamma'}_{\loc}$.
Since $\xi\mapsto|\xi|^q$ is $C^{1,\min\{q-1,1\}}$ on bounded sets,
$F\in C^{1,\gamma''}_{\loc}$ for some $\gamma''>0$, so $h\in C^3_{\loc}$.
We can differentiate $L_\eps h=F$ using symmetric second differences
locally and $Dh\in L^\infty$ in the tail.

The remainder satisfies
\begin{align}
 \Y{\mathcal R} &\le C\delta+C r_1(\Nor h+|t|),\label{res}\\
 \Y{\mathcal R+\delta U^{p_S}\log U}
 &\le C\big((\Nor h+\delta)^2+|t|\X h\big).\label{res2}
\end{align}
Indeed, expand $U^{p_S}\exp(-\delta\log U)(1+h/U)^{p_S-\delta}$
in $\delta$ and $h/U$. The inequality $(n-2s)(p_S-r_1)>n+3\eta$
absorbs the two logarithmic factors in the remainder.
The mean value inequality gives
$\big||Du|^q-|DU|^q\big|\le C\X h\,(1+|x|^2)^{-(n+1-2s)q/2}$.
For \eqref{res}, we use only $|t|\X h\le r_1|t|$.

Apply Lemma~\ref{lin} with
$(a,b,k,\tau,f)=(W,0,|DU|^q,t,\theta\mathcal R)$.
By \eqref{res},
$\Nor h+|t|\le C\delta+C r_1(\Nor h+|t|)$.
Choosing $r_1$ small enough to absorb the last term and then
using \eqref{hom}, we obtain
\begin{equation}\label{sup}
 \Nor h+|t|+\Y F\le C\delta .
\end{equation}
This estimate is uniform in $\eps$ and $\theta$.

\begin{lemma}\label{bern}
If $(h,t)$ satisfies \eqref{hom} with $\X h+|t|\le r_1$,
then
\[
 \sup(1+|x|^2)^{(n+1-2s)/2}|Dh|\le C\delta,
\]
where $C$ is independent of $\eps\in(0,r_0)$, $\theta\in[0,1]$ and
$\delta\in[0,r_1]$.
\end{lemma}
\begin{proof}
Fix a solution with $\eps>0$. If $Dh\equiv0$, the estimate holds. Otherwise, take a
maximizing sequence for $(1+|x|^2)^{(n+1-2s)/2}|Dh(x)|$.

\smallskip
\noindent\textbf{Case 1.} A subsequence tends to infinity.
Since $F$ admits the decomposition \eqref{split}, we can apply
\eqref{fard} to $h=T_\eps F$ by linearity. The homogeneity of
$G_0$ gives
\[
 \lim_{r\to\infty}r^{n+1-2s}\partial_r h(r)=-(n-2s)G_0(e_1)\int F .
\]
By radiality, $|\partial_r h|=|Dh|$ for $r>0$. Along the
maximizing subsequence we thus obtain
\[
 \sup_x(1+|x|^2)^{(n+1-2s)/2}|Dh(x)|
 =(n-2s)G_0(e_1)\left|\int F\right|\le C\delta
\]
by \eqref{sup}, since $\int |F|\le C\Y F$. The limit in
\eqref{fard} is taken for this one solution with $\eps$ fixed.
Only the leading coefficient enters the bound on the supremum.

\smallskip
\noindent\textbf{Case 2.} The maximizing sequence is bounded.
At a maximum point $x$, fix the direction $e=Dh(x)/|Dh(x)|$
and set $z(y)=D_e h(y)$ for all $y$.
Then $z(x)=|Dh(x)|>0$ and
\[
 z(y)\le z(x)\left(\frac{1+|x|^2}{1+|y|^2}\right)^{(n+1-2s)/2}
 \quad y\in\R^n,
\]
with equality at $y=x$. Differentiating $L_\eps h=F$ in
the direction $e$ gives
\begin{align*}
 L_\eps z&=a z+b\cdot Dz+E,\\
 a&=(1-\theta)W+\theta p u^{p-1},\qquad
 b=\theta t q|Du|^{q-2}Du,\\
 E&=(1-\theta)\big((D_e W)h+tD_e(|DU|^q)\big)
  +\theta(pu^{p-1}-W)D_e U+b\cdot D(D_e U).
\end{align*}
We set $|\xi|^{q-2}\xi=0$ at $\xi=0$ by continuity.
Since $|h/U|\le C\delta$ by \eqref{sup} and
$(n-2s)(p-1)>2s+3\eta$, we have
\[
 |p u^{p-1}-W|\le C\delta(1+\log(1+|x|^2))(1+|x|^2)^{-(2s+3\eta)/2}
 \le C'\delta(1+|x|^2)^{-(2s+\eta)/2}.
\]
The bound on $\X h$ defining the ball gives
$|Du|\le C(1+|x|^2)^{(2s-n-1)/2}$, while \eqref{sup} gives
$\Nor h+|t|\le C\delta$. Using $(n+1-2s)(q-1)>4s$,
$|D^i U|\le C(1+|x|^2)^{(2s-n-i)/2}$ for $i\le2$ and
$\big|D(|DU|^q)\big|\le C(1+|x|^2)^{-((n+1-2s)q+1)/2}$,
we obtain
\[
 |a|\le C(1+|x|^2)^{-(2s+\eta)/2},\qquad
 |b|\le C\delta(1+|x|^2)^{-2s},\qquad
 |E|\le C\delta(1+|x|^2)^{-(n+1)/2}.
\]
In particular, the term $(pu^{p-1}-W)D_eU$ in $E$ is bounded
by $C\delta(1+|x|^2)^{-(n+1+\eta)/2}$. The other terms decay
at least as fast as $(1+|x|^2)^{-(n+1+2s)/2}$.

At the contact, the gradients of $z$ and its upper test agree,
and their Hessians are ordered. Thus,
\[
 Dz(x)=-\frac{(n+1-2s)x}{1+|x|^2}z(x),\qquad
 \Delta z(x)\le \frac{Cz(x)}{1+|x|^2}.
\]
The first identity and the equation for $z$ give
\begin{equation}\label{gradup}
 L_\eps z(x)\le C z(x)(1+|x|^2)^{-s}+C\delta(1+|x|^2)^{-(n+1)/2}.
\end{equation}

Choose a smooth radial cutoff $\chi$ equal to one on $B_1$,
zero outside $B_2$, with $0\le\chi\le1$. Set
$\ell=\gamma\sqrt{1+|x|^2}$, where $0<\gamma<1/8$.
For the part of the integral with cutoff $\chi(w/\ell)$,
use the upper test for $z$ on $B_{2\ell}(x)$. There
$1+|y|^2\asymp1+|x|^2$, so the Hessian of the test is bounded
by $C z(x)/(1+|x|^2)$. By symmetry, this part is bounded below
by $-C z(x)\ell^{2-2s}/(1+|x|^2)$.

In the far integral, $z(x)$ contributes
$c z(x)\ell^{-2s}$, where
$c=\cn\int(1-\chi(w))|w|^{-n-2s}\,dw>0$.
To estimate the term at $x+w$ in terms of $\Nor h$, we transfer
the derivative to the kernel. Keep $x$, $\ell$ and $e$ fixed.
Since $D\chi(w/\ell)$ vanishes outside $\ell\le|w|\le2\ell$,
\[
 \left|D_w\big((1-\chi(w/\ell))|w|^{-n-2s}\big)\right|
 \le C |w|^{-n-2s-1}\mathbf 1_{\{|w|\ge\ell\}} .
\]
Writing $J_\ell(w)=(1-\chi(w/\ell))|w|^{-n-2s}$, we obtain
\[
 -\int_{\R^n} z(x+w)J_\ell(w)\,dw
 =\int_{\R^n} h(x+w)D_{w,e}J_\ell(w)\,dw .
\]
There is no inner boundary term since $J_\ell$ vanishes on
$B_\ell$. On $|w|=T>3\sqrt{1+|x|^2}$, the boundary term is bounded by
$C\Nor h\,T^{2s-n}T^{-n-2s}T^{n-1}=C\Nor h\,T^{-n-1}$.
The absolute value of the integral on the right is bounded by
\begin{equation}\label{fargrad}
 C\Nor h\int_{|w|>\ell}(1+|x+w|^2)^{(2s-n)/2}|w|^{-n-2s-1}\,dw
 \le C\Nor h\, (1+|x|^2)^{(2s-n)/2}\ell^{-1-2s}.
\end{equation}
For $\ell<|w|<\sqrt{1+|x|^2}/2$, use
$1+|x+w|^2\ge(1+|x|^2)/4$. For
$\sqrt{1+|x|^2}/2\le |w|\le3\sqrt{1+|x|^2}$, use
$\int_{B_{4\sqrt{1+|x|^2}}}(1+|y|^2)^{(2s-n)/2}\,dy
\le C(1+|x|^2)^s$. The integral in \eqref{fargrad} over this
annulus is at most $C(1+|x|^2)^{-(n+1)/2}$. The same bound
holds on the remaining region since $|x+w|\ge 2|w|/3$ there.
This proves \eqref{fargrad} since $\ell\le\sqrt{1+|x|^2}$.

Finally, $-\eps\Delta z(x)\ge-C\eps z(x)/(1+|x|^2)$ and
$\eps(1+|x|^2)^{s-1}\le1$. Combining the lower bound with
\eqref{gradup} and multiplying by $(1+|x|^2)^{(n+1)/2}$ gives
\[
 \big(c\gamma^{-2s}-C(1+\gamma^{2-2s})\big)
 (1+|x|^2)^{(n+1-2s)/2}|Dh(x)|
 \le C\delta+C\gamma^{-1-2s}\Nor h .
\]
The constants $c$ and $C$ are independent of
$\gamma,\eps,\theta,\delta$ and $x$. Fix $\gamma$ small enough
that the coefficient on the left is positive. By \eqref{sup},
the right-hand side is at most $C_\gamma\delta$.
\end{proof}

\subsection{Construction of the normalized branch}
We compare solutions at the same $\eps$ before passing to the limit
along one subsequence for the entire branch.

\begin{proof}[Proof of Theorem~\ref{branch}]
We first solve the regularized problem and derive uniform estimates for the dependence on $\delta$. We then pass to the limit as $\eps\downarrow0$ to obtain the desired branch.

\noindent\textbf{Step 1.} \emph{Solvability at fixed $\eps>0$.}
For $0\le\eps<r_0$, define
\[
 \mathcal A_\eps(h,t)=\big(h-T_\eps(Wh+t|DU|^q),h(0)\big).
\]
For $\eps>0$, work on $X\times\R$. The source splits as in
\eqref{split} with $f_0=Wh$ and $f_1=t|DU|^q$, so
$\mathcal A_\eps-I$ is compact by Lemma~\ref{kernel}(ii) and the
finite rank of the second component. In the kernel, $h=T_\eps(Wh+t|DU|^q)$
is locally $C^2$ by Section~\ref{inv}. Lemma~\ref{lin} with
$a=W$, $b=0$, $k=|DU|^q$ and $f=0$ gives $h=t=0$.
At $\eps=0$, work on $X_0\times\R$. The source map is bounded into
$Y$, so Lemmas~\ref{kernel}(i) and~\ref{projectlemma} give compactness
of $\mathcal A_0-I$ and injectivity of $\mathcal A_0$, respectively.
The Fredholm alternative gives both inverses. The bound on $X\times\R$
may depend on $\eps$.

Now fix $0<\eps<r_0$ and $0\le\delta\le r_1$.
On the closed ball of radius $r_1$ in $X\times\R$, define
\[
 \mathcal T_\eps(h,t)=\mathcal A_\eps^{-1}
       \big(T_\eps\mathcal R(h,t,\delta),0\big).
\]
The remainder $\mathcal R$ is the difference of the sources in
\eqref{hom} at $\theta=1$ and $\theta=0$. The decomposition
in Section~\ref{viscbounds} and Lemma~\ref{kernel}(ii) thus
make $\mathcal T_\eps$ continuous and compact.

Applying $\mathcal A_\eps$ to $(h,t)=\theta\mathcal T_\eps(h,t)$,
$0\le\theta\le1$, gives \eqref{hom}. Hence, \eqref{sup} and Lemma~\ref{bern} give
$\X h+|t|\le C\delta$ uniformly in $\eps,\theta$. Choose
$0<\delta_0<r_1$ with $C\delta_0<r_1/2$. For $\delta\le\delta_0$,
Schauder's theorem gives a fixed point of $\pi\circ\mathcal T_\eps$,
where $\pi$ retracts radially onto the ball. A boundary fixed point
would satisfy the same estimate for some $0<\theta\le1$, a contradiction.
Thus, the fixed point solves \eqref{hom} at $\theta=1$.

\proofstep{2}{The secant from zero}
Write $(v_*,t)=\mathcal A_0^{-1}(-T_0(U^{p_S}\log U),0)$.
Pairing the first equation with $WZ$ gives $-tK=-G$ by \eqref{proj}.
Thus, for a unique $v_*\in X_0$,
\[
 \mathcal A_0(v_*,G/K)=\big(-T_0(U^{p_S}\log U),0\big).
\]

Take two solutions $(h_i,t_i)$ of \eqref{hom} in the ball at
$\theta=1$ and the same $0<\eps<r_0$, with
$0\le\delta_2\le\delta_1\le\delta_0$. Set $v=h_1-h_2$ and
$\tau=t_1-t_2$. If $\delta_1=0$, both pairs vanish by Step~1 and \eqref{continuity}
is immediate. Assume $\delta_1>0$. The separate gradient bounds
give only $Dv=O(\delta_1+\delta_2)$, insufficient for nearby parameters.
We therefore use the secant
$(w,\beta)=(h_1/\delta_1,t_1/\delta_1)$ from zero.

Step~1 gives $\X w+|\beta|\le C$. By \eqref{hom} and \eqref{res2},
\[
 \begin{aligned}
 w&=T_\eps F_1,\qquad F_1=Ww+\beta |DU|^q-U^{p_S}\log U+R_1,\\
 R_1&=\delta_1^{-1}\mathcal R(h_1,t_1,\delta_1)+U^{p_S}\log U,\qquad
 \Y{R_1}\le C\delta_1 .
 \end{aligned}
\]
Since $w(0)=0$ and $\Y{F_1}\le C$, the bounded inverse of
$\mathcal A_0$ from Step~1 gives
\[
 \begin{aligned}
 \mathcal A_0(w-v_*,\beta-G/K)
 &=\big((T_\eps-T_0)F_1+T_0 R_1,0\big),\\
 \Nor{w-v_*}+|\beta-G/K|&\le C\big(\|T_\eps-T_0\|_{Y\to X_0}+\delta_1\big).
 \end{aligned}
\]

\proofstep{3}{A uniform two-point estimate}
Write $u_i=U+h_i$ and $p_i=p_S-\delta_i$. Subtracting the equations gives
\[
 L_\eps v=a v+b\cdot Dv+\tau |Du_2|^q+(\delta_1-\delta_2) f,\qquad v(0)=0 ,
\]
where
\begin{align*}
 a&=\int_0^1 p_1(u_2+\la v)^{p_1-1}\,d\la,\qquad
 f=-\int_0^1 u_2^{(1-\la)p_2+\la p_1}\log u_2\,d\la,\\
 b&=q t_1\int_0^1 |Du_2+\la Dv|^{q-2}(Du_2+\la Dv)\,d\la .
\end{align*}
The integrand in $b$ is extended by zero at a vanishing gradient.
These formulas hold even for $\delta_1=\delta_2$. Uniformly in $\eps$,
\[
 \begin{aligned}
 &\sup(1+|x|^2)^{(2s+\eta)/2}|a-W|+\sup(1+|x|^2)^{2s}|b|\\
 &\qquad+\Y{|Du_2|^q-|DU|^q}+\Y{f+U^{p_S}\log U}\le C\delta_1 .
 \end{aligned}
\]
Indeed, $\X{h_i}+|t_i|\le C\delta_1$ and $|h_i/U|\le C\delta_1$.
As in \eqref{res2}, $(n-2s)(p_S-r_1)>n+3\eta$ absorbs two
logarithmic factors in the estimates for $a-W$ and $f+U^{p_S}\log U$.
For $b$, use $|Du_2+\la Dv|^{q-1}\le
C(1+|x|^2)^{-(n+1-2s)(q-1)/2}$ and $(n+1-2s)(q-1)>4s$.
The mean value inequality gives the bound on $|Du_2|^q-|DU|^q$.
Decrease $\delta_0$ so that \eqref{small} holds with $k=|Du_2|^q$.

Subtract $(\delta_1-\delta_2)L_\eps w=(\delta_1-\delta_2)F_1$
from the equation for $v$. Write the drift as
\[
 b\cdot Dv=b\cdot D\big(v-(\delta_1-\delta_2)w\big)
               +(\delta_1-\delta_2)b\cdot Dw .
\]
The first term stays in the linear operator. Thus, the pair
$(v-(\delta_1-\delta_2)w,\tau-(\delta_1-\delta_2)\beta)$
satisfies \eqref{linEq} with $k=|Du_2|^q$ and forcing term
\[
 (\delta_1-\delta_2)\big[(a-W)w+b\cdot Dw+\beta(|Du_2|^q-|DU|^q)+f+U^{p_S}\log U-R_1\big].
\]
This function is radial since $b$ is rotation equivariant and $w$
is radial. Its $Y$ norm is at most $C|\delta_1-\delta_2|\delta_1$.
In particular,
$(1+|x|^2)^{(n+\eta)/2}|b\cdot Dw|\le
C\delta_1(1+|x|^2)^{-(1+2s-\eta)/2}$
by the bound on $\X w$. Lemma~\ref{lin} now gives
\[
 \Nor{v-(\delta_1-\delta_2) w}+|\tau-(\delta_1-\delta_2)\beta|\le C|\delta_1-\delta_2|\delta_1 .
\]
Combining this with the estimate for $(w-v_*,\beta-G/K)$ and
interchanging the indices if necessary, we obtain
\begin{equation}\label{continuity}
 \begin{aligned}
 &\Nor{v-(\delta_1-\delta_2)v_*}
   +\left|\tau-(\delta_1-\delta_2)\frac{G}{K}\right|\\
 &\qquad\le C|\delta_1-\delta_2|
      \big(\max\{\delta_1,\delta_2\}+\|T_\eps-T_0\|_{Y\to X_0}\big),\\
 &\Nor v+|\tau|\le C|\delta_1-\delta_2|.
 \end{aligned}
\end{equation}
No division by $\delta_1-\delta_2$ was used. Taking equal parameters
gives uniqueness in the ball for each fixed $0<\eps<r_0$.

\proofstep{4}{A common subsequence}
By Steps~1 and~3, the regularized solutions
$(h_\delta^\eps,t_\delta^\eps)$ form uniformly Lipschitz curves
in $X_0\times\R$. For each $\delta$, \eqref{sup} bounds $t_\delta^\eps$
and $\Y F$, so $h_\delta^\eps=T_\eps F$ is relatively compact in $X_0$
by Lemma~\ref{kernel}(i). From any sequence
$\eps\downarrow0$, extract a subsequence converging on a countable
dense subset of $[0,\delta_0]$. By \eqref{continuity}, the uniform
distance between two curves is bounded by their maximum distance on
a finite $\rho$-net in this subset plus $2C\rho$. The selected curves are uniformly
Cauchy in $X_0\times\R$ and converge to a Lipschitz curve
$(h_\delta,t_\delta)$ along one subsequence for all parameter pairs.

\proofstep{5}{The limiting equation and decay}
The limit satisfies $U+h_\delta\ge U/2$ and $h_\delta(0)=0$.
Integrating the bound of Lemma~\ref{bern} along a segment and passing to
the limit gives
\[
 |h_\delta(x)-h_\delta(y)|\le C\delta |x-y|\int_0^1
 (1+|x+\la(y-x)|^2)^{(2s-n-1)/2}\,d\la .
\]
Thus, $h_\delta$ is locally Lipschitz, and directional difference
quotients at its points of differentiability give the gradient bound
in \eqref{rate} almost everywhere by Rademacher's theorem. By \eqref{far},
each $r^{n-2s}h_\delta^\eps(r)$ has a finite limit at infinity.
Convergence in $X_0$ is uniform after multiplication by $r^{n-2s}$,
so this property passes to $h_\delta$. The tail coefficient of
$u_\delta$ is positive since $u_\delta\ge U/2$.

Since only $h_\delta^\eps$ was regularized, $u^\eps=U+h_\delta^\eps$
satisfies
\[
 L_\eps u^\eps=(u^\eps)^{p_S-\delta}
       +t_\delta^\eps|Du^\eps|^q-\eps\Delta U.
\]
Convergence in $X_0$ implies local uniform and $L^1_{2s}$ convergence.
Since $t_\delta^\eps\to t_\delta$ and $\eps\Delta U\to0$ locally uniformly,
Lemma~\ref{stability} gives \eqref{br} using only test gradients.
Taking $(\delta_1,\delta_2)=(\delta,0)$ in \eqref{continuity} and letting
$\eps\downarrow0$ by Lemma~\ref{kernel}(i) gives $\Nor{h_\delta}\le C\delta$
and $|t_\delta-(G/K)\delta|\le C\delta^2$. Since $G/K>0$, shrinking
$\delta_0$ ensures $t_\delta>0$ for $0<\delta\le\delta_0$.
\end{proof}

\Needspace{19\baselineskip}
\subsection{Prescribed coefficients and first variation}
\begin{proof}[Proof of Theorem~\ref{main}(ii)]
Fix $q>p_S$ and choose $\delta_0$ as in Theorem~\ref{branch}.
For $p_S-\delta_0<p<p_S$, set $\delta=p_S-p$ and $\al=2s/(p-1)$.
Since $q>p_S>p$, we have $(\al+1)q-\al-2s=p+(\al+1)(q-p)>0$.
Given $M>0$, set
\[
 \la=\left(\frac{t_\delta}{M}\right)^{\!1/((\al+1)q-\al-2s)},\qquad
 u(x)=\la^\al u_\delta(\la x).
\]
Since $\al p=\al+2s$, \eqref{scale} preserves the coefficient
of $u^p$ and gives $t_\delta\la^{\al+2s-(\al+1)q}=M$.
The scaled solution belongs to $L^1_{2s}$, and its positive
tail coefficient is that of $u_\delta$ multiplied by
$\la^{\al+2s-n}$. Thus, the same $\delta_0$ works for every $M>0$.
\end{proof}

We now give a more precise description of the normalized
branch obtained in Theorem~\ref{branch}.

\begin{cor}\label{secant}
There is a unique radial $v_*\in X_0$ satisfying
\[
 v_*=T_0(Wv_*+\tfrac{G}{K}|DU|^q-U^{p_S}\log U),\qquad v_*(0)=0 .
\]
The branch of Theorem~\ref{branch} satisfies
\begin{equation}\label{tangent}
 \Nor{h_\delta-\delta v_*}+|t_\delta-(G/K)\delta|\le C\delta^2 .
\end{equation}
For all distinct $\delta_1,\delta_2\in[0,\delta_0]$,
\begin{equation}\label{twoslope}
 \left\|\frac{h_{\delta_1}-h_{\delta_2}}{\delta_1-\delta_2}-v_*\right\|_0+
 \left|\frac{t_{\delta_1}-t_{\delta_2}}{\delta_1-\delta_2}-\frac{G}{K}\right|
 \le C\max\{\delta_1,\delta_2\} .
\end{equation}
Consequently, on a possibly shorter interval, the coefficient is strictly
increasing and bi-Lipschitz. Using $t$ as the parameter, we have
$p(t)=p_S-(K/G)t+O(t^2)$ as $t\downarrow0$.
\end{cor}
\begin{proof}
Step~2 of the proof of Theorem~\ref{branch} gives the unique $v_*$.
Passing to the limit in \eqref{continuity} along the common subsequence
of Step~4 and using Lemma~\ref{kernel}(i) bounds the error by
$C|\delta_1-\delta_2|\max\{\delta_1,\delta_2\}$.
Set $\delta_2=0$ for \eqref{tangent}, or divide by
$|\delta_1-\delta_2|$ for distinct parameters to obtain \eqref{twoslope}.

If $C\delta_0\le G/(2K)$, all slopes of $t_\delta$ lie in
$[G/(2K),3G/(2K)]$. In particular, $\delta=O(t_\delta)$, so
\eqref{tangent} gives $\delta=(K/G)t_\delta+O(t_\delta^2)$.
The expansion of $p(t)$ follows.
\end{proof}

\begin{remark}\label{limits}
	For fixed $M>0$, let
	$v_\delta(x)=\la^\al u_\delta(\la x)$ be the rescaled solution
	constructed in the proof of Theorem~\ref{main}(ii).
	Then $\delta\mapsto v_\delta$ is continuous from
	$(0,\delta_0)$ into $X_0$.
	Indeed, on compact subintervals, the dilation operators are
	uniformly bounded on $X_0$. For each fixed profile, continuity
	under dilation follows from local uniform continuity and the
	existence of the limit of $r^{n-2s}u_\delta(r)$ at infinity.
	The assertion then follows from Theorem~\ref{branch}(ii). However, the rescaled branch has no continuous extension
	to $\delta=0$ in $X_0$. In fact, by \eqref{rate},
	\[
	\lim_{r\to\infty}r^{n-2s}v_\delta(r)
	=\la^{\al+2s-n}\big(U(0)+O(\delta)\big)
	\to+\infty
	\quad\text{as }\delta\downarrow0,
	\]
	since $\la\to0$ and $\al\to(n-2s)/2$.
\end{remark}

\section{Solutions and supersolutions on the scaling curve}\label{scaling}

Throughout this section, $q=q_s(p)$ and $\al=2s/(p-1)$, so
$\al p=\al+2s=q(\al+1)$. In particular, the dilation in \eqref{scale}
preserves $M$. We first treat the equation and then classify the
possible amplitudes of positive supersolutions. In Section~\ref{criterion},
we determine the admissible coefficients and prove the gap at $s=1/2$.

\subsection{Proof of Theorem~\ref{coefficient}}\label{signed}
The following closedness result holds for all $p>1$. We use it in
the proofs of Theorem~\ref{coefficient}(iii) and Corollary~\ref{ranges}(ii).

\begin{lemma}\label{closedness}
Let $p_j>1$ and $M_j\in\R$ satisfy $p_j\to p>1$ and $M_j\to M\in\R$.
If, for each $j$, the equation
\[
 (-\Delta)^s u_j=u_j^{p_j}+M_j|Du_j|^{q_j}
 \qquad\text{in }\R^n,\qquad q_j=q_s(p_j),
\]
admits a positive viscosity solution, then \eqref{eq} admits a positive
viscosity solution with $q=q_s(p)$ and coefficient $M$.
\end{lemma}
\begin{proof}
\proofstep{1}{A uniform tail estimate}
For $M<0$, we cannot infer that $(-\Delta)^s v\ge0$.
Instead, we use the quadratic lower test in Lemma~\ref{mass}(ii).
We claim that every nonnegative supersolution $v$ of \eqref{eq}
with $v(0)=1$ satisfies, for every $R>0$,
\begin{equation}\label{negativeTail}
 \int_{|z|>2R}\frac{v(z)}{|z|^{n+2s}}\,dz
 \le C_{n,s}\big(R^{-2s}+\max\{-M,0\}(2/R)^q\big).
\end{equation}
Indeed, the zero test in Section~\ref{tests} gives $v>0$.
Apply \eqref{quad} with $x=0$, $H=R$ and $F(v,\xi)=v^p+M|\xi|^q$.
At the minimizing point $w$, we have $|w|<R$, so the test gradient
has norm at most $2/R$ and $F$ is bounded below by
$\min\{M,0\}(2/R)^q$. For $|z|>2R$, we have
$R<|z-w|\le3|z|/2$. Substitution in \eqref{quad} gives
\eqref{negativeTail}. For $(p_j,M_j)$, the right-hand side tends to
zero uniformly in $j$ as $R\to\infty$, since $q_j\to q>0$ and
$\sup_j|M_j|<\infty$.

\proofstep{2}{Normalization by scaling}
Set $\al_j=2s/(p_j-1)$. Following \cite[Lemma~5.1]{PQS}, start at any
point $x$. Whenever possible, move to a point within distance
$j u_j(x)^{-1/\al_j}$ at which the value of $u_j$ exceeds $2u_j(x)$.
For fixed $j$, the successive distance bounds decrease geometrically.
Thus, an infinite sequence of such points would converge to a finite
point while the values of $u_j$ tend to infinity, contradicting continuity.
At the stopping point $x_j$, set
\[
 A_j=u_j(x_j),\qquad v_j(z)=A_j^{-1}u_j(x_j+A_j^{-1/\al_j}z).
\]
Then $v_j(0)=1$ and $v_j\le2$ on $B_j$. By \eqref{scale}, $v_j$
solves the same equation as $u_j$, with coefficient $M_j$.

\proofstep{3}{Compactness and passage to the limit}
Fix $L\ge1$. For $|a|\le L+1$, the integrals of
$v_j(a+h)|h|^{-n-2s}$ over $|h|\ge1/4$ are uniformly bounded for
large $j$. On $|a+h|\le4(L+1)$, use $v_j\le2$. On the complement,
use $|h|\ge3|a+h|/4$ and \eqref{negativeTail} with $R=2(L+1)$.
Applying Lemma~\ref{localmod} in both directions gives equicontinuity
on $B_L$. A diagonal subsequence converges locally uniformly to a
function $v$ with $v(0)=1$ and $0\le v\le2$.
The uniform tail estimate in Step~1 gives convergence in
$L^1_{2s}(\R^n)$ as well. Since $r^{p_j}+M_j|\xi|^{q_j}$ converges
locally uniformly to $r^p+M|\xi|^q$ for $r\ge0$ and $\xi\in\R^n$,
Lemma~\ref{stability} shows that $v$ solves \eqref{eq}.
As $v(0)=1$, the zero test gives $v>0$.
\end{proof}

\begin{proof}[Proof of Theorem~\ref{coefficient}]
By the zero test in Section~\ref{tests}, it suffices to exclude positive solutions.

\smallskip
\noindent\textbf{(i)} Since $q=q_s(p)$, the exponent of $u$ in
\eqref{D} vanishes. Choose $M_0$ larger than the bound in
Proposition~\ref{bound}.

\smallskip
\noindent\textbf{(ii)} If $1<p\le p_L$, then $\al\ge n$.
Lemma~\ref{liminf} therefore excludes even positive supersolutions.

\smallskip
\noindent\textbf{(iii)} Fix $p_L<p<p_S$. Since $q_s(p)<p$,
Theorem~\ref{main}(i) excludes positive solutions for $M>0$,
and Proposition~\ref{boundedcentres} does so for $M=0$.
By Lemma~\ref{closedness}, the set of parameters admitting no positive
solution is open. It therefore contains $\{p\}\times[-\eps_0,0]$
for some $\eps_0>0$.

To obtain the asserted behaviour as $p\downarrow p_L$, fix $L>0$.
By (ii), the compact segment $\{p_L\}\times[-L,0]$ lies in the same
open set. Thus, $\{p\}\times[-L,0]$ also lies in this set whenever
$p>p_L$ is sufficiently close to $p_L$. Taking $L=1,2,\ldots$ on
nested right neighbourhoods shrinking to $p_L$, we can choose
$\eps_0\to\infty$ as $p\downarrow p_L$.
\end{proof}

\subsection{Proof of Theorem~\ref{super}}\label{proofsuper}
We first establish a property of smooth powers used to prescribe the
weighted limit at infinity. Lemma~\ref{liminf} and an exterior comparison
will give the necessary conditions.

The monotonicity and concavity in Lemma~\ref{smoothpower} follow from Huang's formula
\cite{Huang} and Pfaff's transformation
as in \cite[Section~4]{FV}. Indeed, the weighted fractional Laplacian
below is a positive multiple of
\({}_2F_1(-s,\beta/2+s;n/2;|x|^2/(1+|x|^2))\),
whose nonconstant coefficients are negative.
We give a direct proof by symmetrization.

\begin{lemma}\label{smoothpower}
Let $0<\beta<n$ and $w(x)=(1+|x|^2)^{-\beta/2}$.
Then $(1+|x|^2)^{(\beta+2s)/2}(-\Delta)^s w(x)$ is strictly decreasing and
strictly concave in $|x|^2/(1+|x|^2)$ and tends to $\cpow(\beta)$
as $|x|\to\infty$.
\end{lemma}
\begin{proof}
Let $x=re$, $r\ge0$, $|e|=1$, and $t=r/\sqrt{1+r^2}$.
Symmetrizing with $h=\sqrt{1+r^2}\,z$ gives
\[
 (1+r^2)^{(\beta+2s)/2}(-\Delta)^s w(re)
 =\frac{\cn}{2}\int_{\R^n}
 \frac{2-(1+|z|^2+2t e\cdot z)^{-\beta/2}
         -(1+|z|^2-2t e\cdot z)^{-\beta/2}}{|z|^{n+2s}}\,dz .
\]
For $z\ne\pm e$, we have $2|e\cdot z|<1+|z|^2$, so both binomial
series converge absolutely even at $t=1$. In their sum the odd powers
of $t$ cancel and, if $e\cdot z\ne0$, all even powers have positive
coefficients. Thus, for almost every $z$, the numerator is strictly
decreasing and strictly concave in $t^2$ on $[0,1]$.

Uniformly in $t$, the numerator is $O(|z|^2)$ near zero by Taylor's
formula and bounded for $|z|\ge2$. On $1/2\le |z|\le2$ the sum of the
powers is bounded by its value at $t=1$, namely
$|e+z|^{-\beta}+|e-z|^{-\beta}$, which is integrable since $\beta<n$.
Integration therefore preserves both strict inequalities. By dominated
convergence and \eqref{power}, the limit as $t\uparrow1$ is
$(-\Delta)^s(|\cdot|^{-\beta})(e)=\cpow(\beta)$.
\end{proof}

\begin{proof}[Proof of Theorem~\ref{super}]
We first derive the necessary conditions on $p$ and on the
weighted lower limit $\mu$ at infinity. We then construct
smooth, bounded, positive radial strict supersolutions
realizing each admissible positive amplitude, treating
$M\ge0$ and $M<0$ separately. Finally, we show that zero
can also be realized whenever it belongs to the closure
of the set of admissible amplitudes.
\proofstep{1}{Necessary conditions}
Let $u$ be a positive supersolution of \eqref{eq}. By Lemma~\ref{liminf},
$p>p_L$ and $\mu=\liminf_{|x|\to\infty}|x|^\al u(x)<\infty$.
If $\mu>0$, dividing \eqref{mu} by $\mu$ gives \eqref{amplitude}
with $A=\mu$.

Suppose $\mu=0$. If there were arbitrarily small $a>0$ such that
\begin{equation}\label{smallbarrier}
 a\cpow(\al)\le M(\al a)^q ,
\end{equation}
we could choose such an $a$ with $a\psi_\al\le u$ on a fixed closed
ball outside which \eqref{barrier} holds for $\beta=\al$. Outside it,
\[
 (-\Delta)^s(a\psi_\al)<a\cpow(\al)|x|^{-\al-2s}
 \le M|D(a\psi_\al)|^q .
\]
A negative infimum of $u-a\psi_\al$ would be attained outside the
ball because $\psi_\al\to0$ and $u\ge0$. Shifting $a\psi_\al$ by
this infimum would give a global lower test contradicting \eqref{ineq}.
We would have $u\ge a\psi_\al$ and hence $\mu\ge a>0$, a contradiction.

Thus $\cpow(\al)-M\al^q a^{q-1}>0$ for all sufficiently small $a>0$.
Also, if zero belongs to the closure in the theorem, this
difference is positive along a sequence tending to zero by
\eqref{amplitude}, hence for all small $a>0$ by monotonicity.
In either case,
\[
 \lim_{a\downarrow0}
 \frac{\cpow(\al)-M\al^q a^{q-1}-a^{p-1}}{a}=+\infty .
\]
Indeed, the positive difference $\cpow(\al)-M\al^q a^{q-1}$ can tend
to zero only if $\cpow(\al)=0$, $M<0$ and $q>1$. The quotient then equals
$a^{q-2}(|M|\al^q-a^{p-q})$, which tends to infinity since
$q<\min\{2,p\}$. In particular, if $\mu=0$, every sufficiently small
positive amplitude satisfies \eqref{amplitude}. This proves necessity
and places $\mu$ in the stated closure.

\proofstep{2}{Positive amplitudes for $M\ge0$}
Let $p>p_L$. The positive amplitudes satisfying \eqref{amplitude}
form a relatively closed subset of $(0,\infty)$. Fix any such $A$,
write $r=|x|$ and set
\[
 w(x)=(1+r^2)^{-\al/2},\qquad u=Aw,\qquad
 t=\frac{r}{\sqrt{1+r^2}} .
\]
The scaling identities give
\begin{equation}\label{smoothres}
 \frac{(1+r^2)^s}{u}\big((-\Delta)^s u-u^p-M|Du|^q\big)
 =(1+r^2)^{(\al+2s)/2}(-\Delta)^s w
   -A^{p-1}-M\al^q A^{q-1}t^q .
\end{equation}
For $M\ge0$, Lemma~\ref{smoothpower} shows that the right-hand side
decreases strictly to $\cpow(\al)-A^{p-1}-M\al^q A^{q-1}\ge0$.
Hence $u$ is a strict supersolution and $r^\al u(r)\to A$.

\proofstep{3}{Positive amplitudes for $M<0$}
Fix any $A>0$ satisfying \eqref{amplitude}. Here the right-hand side of \eqref{smoothres} is strictly concave
in $t^2$, but positivity at the origin requires
$A^{p-1}<(-\Delta)^s w(0)$. To realize every admissible $A$, including
equality in \eqref{amplitude}, we use
\[
 \tau=\min\{2s,1\},\qquad u_0(x)=A(1+r^\tau)^{-\al/\tau}.
\]
We first prove the strict inequality for $r>0$.

If $2s<1$, write $u_0/A=H(V)$, where
\[
 V(x)=|x|^{-\al},\qquad H(y)=y(1+y^{p-1})^{-1/(p-1)} .
\]
The function $H$ is strictly concave and $H'(y)y^p=H(y)^p$ for $y>0$.
Integrating the tangent inequality at $V(x)$ and using \eqref{power}
gives
\[
 (-\Delta)^s(u_0/A)>H'(V(x))(-\Delta)^s V(x)
 =\cpow(\al)(u_0/A)^p .
\]
The tangent error is positive for almost every $z$, is $O_x(|z-x|^2)$ near
$x$ and is integrable near zero since $\al<n$.
Moreover,
\[
 \frac{|D(u_0/A)|^q}{(u_0/A)^p}
 =\al^q(1+r^{-2s})^{q(1-2s)/(2s)}\ge\al^q .
\]
Since $M<0$, these two inequalities and \eqref{amplitude} yield
$(-\Delta)^s u_0>u_0^p+M|Du_0|^q$.

If $2s\ge1$, then $u_0(x)=A(1+r)^{-\al}$. At $x=re$ with $|e|=1$,
the function $A|z+e|^{-\al}$ lies above $u_0$ and agrees with it to
first order at $x$. Subtracting the two integrals with the same
truncation and using \eqref{power}, we obtain
\begin{equation}\label{shiftpower}
 (-\Delta)^s u_0(x)-\frac{A\cpow(\al)}{(1+r)^{\al+2s}}
 =\cn\int_{\R^n}\frac{A|z+e|^{-\al}-u_0(z)}{|z-x|^{n+2s}}\,dz>0 .
\end{equation}
The numerator is $O_x(|z-x|^2)$ near $x$, the pole at $-e$ is
integrable since $\al<n$, and the triangle inequality is strict off
the ray through $e$. As $|Du_0(x)|=\al A(1+r)^{-\al-1}$,
\eqref{amplitude} again gives the strict inequality.

We round off the tip in both cases. Identify $u_0$ with its radial
profile, take $0\le\zeta\in C_c^\infty((1/2,1))$ with $\int\zeta=1$
and set
\[
 u_\eps(r)=\int_{1/2}^1 u_0(\max\{r,\eps b\})\zeta(b)\,db .
\]
Then $u_\eps\le u_0$, with equality for $r\ge\eps$, and $u_\eps$
is constant for $r\le\eps/2$. For $r>0$,
\[
 u_\eps'(r)=u_0'(r)\int_0^{r/\eps}\zeta(b)\,db ,
\]
where $\zeta$ is extended by zero. Thus $u_\eps$ is smooth.
For $r\ge\eps$ the values and gradients agree and
$(-\Delta)^s u_\eps\ge(-\Delta)^s u_0$, so strictness persists there.

To prove
\begin{equation}\label{rounded}
 \inf_{|x|\le\eps}(-\Delta)^s u_\eps(x)\longrightarrow+\infty
 \qquad\text{as }\eps\downarrow0 ,
\end{equation}
observe that
\[
 \Delta u_0=-A\al r^{\tau-2}(1+r^\tau)^{-\al/\tau-2}
 \big[n+\tau-2+(n-\al-2)r^\tau\big]<0
\]
for small $r>0$, since $n+\tau-2>0$. As $u_0'<0$, the formula for
$u_\eps'$ gives $\Delta u_\eps\le0$ in $B_{5\eps}$ for small $\eps$.
For $|x|\le\eps$, we have $B_{4\eps}(x)\subset B_{5\eps}$. The spherical mean
inequality then gives a nonnegative contribution from $|h|<4\eps$.
For $4\eps\le |h|\le1$,
\[
 u_\eps(x)-u_\eps(x+h)
 \ge u_0(\eps)-u_0(|h|-\eps)\ge c A |h|^\tau ,
\]
by the mean value theorem applied to $(1+y)^{-\al/\tau}$ on $[0,1]$
and $(|h|-\eps)^\tau-\eps^\tau\ge
((3/4)^\tau-(1/4)^\tau)|h|^\tau$. The remaining tail is nonnegative.
This gives \eqref{rounded}, since
\[
 (-\Delta)^s u_\eps(x)\ge c A\int_{4\eps}^1
 y^{\tau-1-2s}\,dy\longrightarrow+\infty .
\]
For small $\eps$ this exceeds $A^p\ge u_\eps^p+M|Du_\eps|^q$ in the
inner ball. The weighted limit at infinity is still $A$.

\proofstep{4}{Realizing zero}
Fix $M$ for which zero lies in the closure of the positive amplitudes
satisfying \eqref{amplitude}. Given any $\ell>0$, we construct $v$ such
that $r^\al v(r)\log r\to\ell$.
Fix $0<\eta_0<n-\al$ and write $\rho=(1+r^2)^{1/2}$, $t=r/\rho$.
For $0<\eta\le\eta_0$, let
\[
 v=\rho^{-\al}a,\qquad a=\ell\int_0^\eta\rho^{-b}\,db,\qquad
 d=\frac{\int_0^\eta b\rho^{-b}\,db}{\int_0^\eta\rho^{-b}\,db}.
\]
Restricting the double integral for $(a/\ell)^2$ to $b_1+b_2\le\eta$
gives $d\le a/\ell\le\eta$. Also, $|Dv|=vt(\al+d)/\rho$.

For $\al\le\beta\le\al+\eta_0$, Lemma~\ref{smoothpower} gives
\[
 \rho^{\beta+2s}(-\Delta)^s(\rho^{-\beta})
 \ge (1-t^q)c+t^q\cpow(\beta).
\]
Indeed, the weighted profile lies above its chord in $t^2$ and
decreases, so replacing $t^2$ by $t^q\ge t^2$ in the chord lowers
the bound. A uniform lower bound $c>0$ at the origin follows by
restricting the integral there to $1\le|h|\le2$.
The symmetric second differences of $\rho^{-\beta}$ are bounded
by $C\min\{|h|^2,1\}$ uniformly in $\beta$, so we may interchange
the fractional Laplacian and the integral defining $v$.
Averaging the last inequality with $\beta=\al+b$ and weight
$\rho^{-b}$, and using $\cpow(\al+b)\ge\cpow(\al)-Cb$ by
\eqref{powconst}, we obtain
\[
 \frac{\rho^{2s}}v\big((-\Delta)^s v-v^p-M|Dv|^q\big)
 \ge (1-t^q)c+t^q\big(\cpow(\al)-M(\al+d)^q a^{q-1}-Cd\big)-a^{p-1}.
\]
For small $a$, Step~1 gives $\cpow(\al)-M\al^q a^{q-1}>0$. Hence
\[
 \begin{aligned}
 \cpow(\al)-M(\al+d)^q a^{q-1}
 &= (1+d/\al)^q\big(\cpow(\al)-M\al^q a^{q-1}\big)
    -\big((1+d/\al)^q-1\big)\cpow(\al)\\
 &\ge \cpow(\al)-M\al^q a^{q-1}-Cd .
 \end{aligned}
\]
Consequently, for this $M$ and all sufficiently small $a>0$,
\begin{equation}\label{logres}
 \frac{\rho^{2s}}v\big((-\Delta)^s v-v^p-M|Dv|^q\big)
 \ge \min\{c,\cpow(\al)-M\al^q a^{q-1}\}-a^{p-1}-Ca/\ell .
\end{equation}
Here $c$ and $C$ are independent of $r,\eta,\ell$. For the prescribed
$\ell$, the limit in Step~1 gives
$\cpow(\al)-M\al^q a^{q-1}-a^{p-1}>Ca/\ell$ for all sufficiently
small $a>0$. We also have $c-a^{p-1}>Ca/\ell$ for such $a$.
Since $0<a\le\ell\eta$, we can now choose $\eta$ so that the right-hand
side of \eqref{logres} is positive everywhere. Thus $v$ is a smooth,
bounded, positive radial supersolution with strict inequality throughout $\R^n$.
For $r>0$, $a=\ell(1-\rho^{-\eta})/\log\rho$, so
\[
 \lim_{r\to\infty}r^\al v(r)\log r=\ell,\qquad
 \lim_{r\to\infty}r^\al v(r)=0 .
\]
This completes the proof.
\end{proof}

\subsection{Proof of Corollary~\ref{ranges}}\label{criterion}
\begin{proof}[Proof of Corollary~\ref{ranges}]
\noindent\textbf{(i)} By Theorem~\ref{super}, positive supersolutions exist precisely when
\[
 M\le \al^{-q}\big(\cpow(\al) A^{1-q}-A^{p-q}\big)
 \qquad\text{for some }A>0 .
\]
The expression on the right tends to $-\infty$ as $A\to\infty$.
Its derivative is
\[
 \frac{(1-q)\cpow(\al)-(p-q)A^{p-1}}{\al^q A^q}.
\]
If $(1-q)\cpow(\al)>0$, the unique maximum is given by
\eqref{optimalM}, since $(1-q)/(p-q)=(1-2s)/p$.
The maximum has the sign of $\cpow(\al)$ and is attained, so the
endpoint is included. If $q=1$, the supremum $\cpow(\al)/\al$ is
never attained. In all remaining cases the expression is strictly
decreasing. Its limit as $A\downarrow0$ is $+\infty$ if $q>1$ and
$\cpow(\al)>0$, and zero otherwise. This gives the stated ranges,
including $M<0$ at $p=p_{Se}$.

\smallskip
\noindent\textbf{(ii)} Let $s=1/2$ and fix $p>p_L$. If (ii) failed, taking
$\eta=1/j$ in \eqref{halfgap} would give, for each $j\ge1$, a positive
solution of \eqref{eq} with coefficient $M_j$ satisfying
\[
 \frac{\cpow(\al)}{\al}-\frac1j\le M_j<\frac{\cpow(\al)}{\al},
\]
where the strict upper bound follows from part~(i).
Lemma~\ref{closedness} would then give a positive solution at
$M=\cpow(\al)/\al$, contradicting part~(i).
\end{proof}

\begin{remark}\label{product}
For $s<1/2$, $p>p_{Se}$, and $0<M\le M_*$, take $\theta=2s/q\in(0,1)$, so that
$p(1-\theta)=1-2s$. The arithmetic--geometric mean inequality in
Section~\ref{background} turns each positive supersolution into a
nonconstant supersolution of the product inequality with exponents
$(1-2s,2s)$. The coefficient of the product is the first term below.
For the product alone, \cite[Theorem~1.4(iii)]{LSm} gives the last
term as the sharp upper bound. For the sum, we have
\[
 \frac{M^\theta}{\theta^\theta(1-\theta)^{1-\theta}}
 \le \frac{M_*^\theta}{\theta^\theta(1-\theta)^{1-\theta}}
 =\frac{\cpow(\al)}{\al^{2s}}
 \le \max_{0<\beta<n-2s}\frac{\cpow(\beta)}{\beta^{2s}} .
\]
The first inequality follows from $M\le M_*$. For the identity,
use $A_*^{p-1}=(1-\theta)\cpow(\al)$ and
$\theta(1-q)=(1-\theta)(p-1)$. Thus, the bound for the sum is
strictly sharper unless $\al$ maximizes the quotient.
\end{remark}

\Needspace{7\baselineskip}
\begin{remark}\label{residual}
In either case of \eqref{optimalM}, let $M\le M_*$ have the sign of $M_*$. Then
\eqref{smallbarrier} holds for all small $a>0$, so the amplitudes in
\eqref{amplitude} are bounded away from zero. At $M=M_*$ the only
admissible amplitude is $A_*$. Thus, by Theorem~\ref{super}, every
positive supersolution satisfies
\[
 \liminf_{|x|\to\infty}|x|^\al u(x)=A_* .
\]

In particular, at this endpoint no positive supersolution can satisfy
$(-\Delta)^su\ge(1+\eta)u^p+M_*|Du|^q$ outside a ball for any fixed
$\eta>0$. Otherwise, the contacts used to prove \eqref{mu} in Lemma~\ref{liminf}
would give $(1+\eta)A_*^{p-1}+M_*\al^q A_*^{q-1}\le\cpow(\al)$,
contrary to equality in \eqref{amplitude}.
\end{remark}

\Needspace{8\baselineskip}
\section*{Acknowledgements}
This work was supported by the Natural Science Foundation of Heilongjiang
Province (Grant No.~PL2025A006) and the Program for Young Talents of Basic
Research in University of \mbox{Heilongjiang} Province (Grant No.~YQJH2025116). AI tools assisted with mathematical exploration and manuscript preparation. The authors carefully revised and verified all AI-assisted content and take responsibility for the entire manuscript, including all mathematical statements and proofs.


\begin{thebibliography}{99}
\fontsize{9.5}{11.5}\selectfont
\setlength{\itemsep}{0.72pt}
\setlength{\parskip}{0pt}
\setlength{\parsep}{0pt}
\justifying
\setlength{\emergencystretch}{2em}

\bibitem{BI}
G. Barles and C. Imbert,
Second-order elliptic integro-differential equations: viscosity solutions' theory revisited,
\emph{Ann. Inst. H. Poincar\'e C Anal. Non Lin\'eaire} \textbf{25} (2008), 567--585.
\dref{10.1016/j.anihpc.2007.02.007}.

\bibitem{BDP}
B. Barrios and L. M. Del Pezzo,
Study of the existence of supersolutions for nonlocal equations with gradient terms,
\emph{Milan J. Math.} \textbf{88} (2020), 267--294.
\dref{10.1007/s00032-020-00314-7}. \preprint{2001.04299v2}.

\bibitem{BDGQ}
B. Barrios, L. M. Del Pezzo, J. Garc\'ia-Meli\'an, and A. Quaas,
A priori bounds and existence of solutions for some nonlocal elliptic problems,
\emph{Rev. Mat. Iberoam.} \textbf{34} (2018), 195--220.
\dref{10.4171/RMI/983}.

\bibitem{BQhenon}
B. Barrios and A. Quaas,
The sharp exponent in the study of the nonlocal H\'enon equation in $\mathbb R^N$:
a Liouville theorem and an existence result,
\emph{Calc. Var. Partial Differential Equations} \textbf{59} (2020), Paper No.~114.
\dref{10.1007/s00526-020-01763-z}.

\bibitem{BBS}
M. Bhakta, A. Biswas, and A. Sen,
Liouville results for supersolutions of fractional $p$-Laplacian equations with gradient nonlinearities,
\emph{Proc. Amer. Math. Soc.} \textbf{154} (2026), 3823--3835.
\dref{10.1090/proc/17677}.

\bibitem{BGV}
M.-F. Bidaut-V\'eron, M. Garcia-Huidobro, and L. V\'eron,
A priori estimates for elliptic equations with reaction terms involving the function and its gradient,
\emph{Math. Ann.} \textbf{378} (2020), 13--56.
\dref{10.1007/s00208-019-01872-x}.

\bibitem{BGVcorr}
M.-F. Bidaut-V\'eron, M. Garcia-Huidobro, and L. V\'eron,
Correction: A priori estimates for elliptic equations with reaction terms
involving the function and its gradient,
\emph{Math. Ann.} \textbf{392} (2025), 1481--1482.
\dref{10.1007/s00208-025-03133-6}.

\bibitem{BGVrad}
M.-F. Bidaut-V\'eron, M. Garcia-Huidobro, and L. V\'eron,
Radial solutions of scaling invariant nonlinear elliptic equations with mixed reaction terms,
\emph{Discrete Contin. Dyn. Syst.} \textbf{40} (2020), 933--982.
\dref{10.3934/dcds.2020067}.

\bibitem{BQT}
A. Biswas, A. Quaas, and E. Topp,
Nonlocal Liouville theorems with gradient nonlinearity,
\emph{J. Funct. Anal.} \textbf{289} (2025), Paper No.~111008.
\dref{10.1016/j.jfa.2025.111008}.

\bibitem{BQext}
R. Biswas and A. Quaas,
Nonexistence of positive supersolutions for semilinear fractional elliptic
equations in exterior domains,
\emph{Nonlinearity} \textbf{38} (2025), Paper No.~095007.
\dref{10.1088/1361-6544/ae0115}.

\bibitem{CGS}
L. A. Caffarelli, B. Gidas, and J. Spruck,
Asymptotic symmetry and local behavior of semilinear elliptic equations with critical Sobolev growth,
\emph{\mbox{Comm.} Pure Appl. Math.} \textbf{42} (1989), 271--297.
\dref{10.1002/cpa.3160420304}.

\bibitem{CS}
L. Caffarelli and L. Silvestre,
Regularity theory for fully nonlinear integro-differential equations,
\emph{\mbox{Comm.} Pure Appl. Math.} \textbf{62} (2009), 597--638.
\dref{10.1002/cpa.20274}.

\bibitem{CW}
H. Chen and T. Weth,
The Poisson problem for the fractional Hardy operator: distributional identities and singular solutions,
\emph{Trans. Amer. Math. Soc.} \textbf{374} (2021), 6881--6925.
\dref{10.1090/tran/8443}.

\bibitem{CLL}
W. Chen, C. Li, and Y. Li,
A direct method of moving planes for the fractional Laplacian,
\emph{Adv. Math.} \textbf{308} (2017), 404--437.
\dref{10.1016/j.aim.2016.11.038}.

\bibitem{CLOsub}
W. Chen, C. Li, and B. Ou,
Qualitative properties of solutions for an integral equation,
\emph{Discrete Contin. Dyn. Syst.} \textbf{12} (2005), 347--354.
\dref{10.3934/dcds.2005.12.347}.

\bibitem{CLO}
W. Chen, C. Li, and B. Ou,
Classification of solutions for an integral equation,
\emph{\mbox{Comm.} Pure Appl. Math.} \textbf{59} (2006), 330--343.
\dref{10.1002/cpa.20116}.

\bibitem{CLZ}
W. Chen, Y. Li, and R. Zhang,
A direct method of moving spheres on fractional order equations,
\emph{J. Funct. Anal.} \textbf{272} (2017), 4131--4157.
\dref{10.1016/j.jfa.2017.02.022}.

\bibitem{CG}
M. Cirant and A. Goffi,
On the Liouville property for fully nonlinear equations with superlinear first-order terms,
\emph{Contemp. Math.} \textbf{781} (2023), 7--39.
\dref{10.1090/conm/781/15707}.

\bibitem{DPS}
J. D\'avila, M. del Pino, and Y. Sire,
Nondegeneracy of the bubble in the critical case for nonlocal equations,
\emph{Proc. Amer. Math. Soc.} \textbf{141} (2013), 3865--3870.
\dref{10.1090/S0002-9939-2013-12177-5}.

\bibitem{DMPV}
S. Dipierro, M. Medina, I. Peral, and E. Valdinoci,
Bifurcation results for a fractional elliptic equation with critical exponent in $\mathbb R^n$,
\emph{Manuscripta Math.} \textbf{153} (2017), 183--230.
\dref{10.1007/s00229-016-0878-3}.

\bibitem{FQ}
P. Felmer and A. Quaas,
Fundamental solutions and Liouville type theorems for nonlinear integral operators,
\emph{Adv. Math.} \textbf{226} (2011), 2712--2738.
\dref{10.1016/j.aim.2010.09.023}.

\bibitem{FV}
F. Ferrari and I. E. Verbitsky,
Radial fractional Laplace operators and Hessian inequalities,
\emph{J. Differential Equations} \textbf{253} (2012), 244--272.
\dref{10.1016/j.jde.2012.03.024}.

\bibitem{FSZ}
R. Filippucci, Y. Sun, and Y. Zheng,
A priori estimates and Liouville type results for quasilinear elliptic equations
involving gradient terms,
\emph{J. Anal. Math.} \textbf{153} (2024), 367--400.
\dref{10.1007/s11854-024-0341-4}.

\bibitem{GRSZ}
N. Ghoussoub, F. Robert, S. Shakerian, and M. Zhao,
Mass and asymptotics associated to fractional Hardy--Schr\"odinger
operators in critical regimes,
\emph{Comm. Partial Differential Equations} \textbf{43} (2018), 859--892.
\dref{10.1080/03605302.2018.1476528}.

\bibitem{GS}
B. Gidas and J. Spruck,
Global and local behavior of positive solutions of nonlinear elliptic equations,
\emph{\mbox{Comm.} Pure Appl. Math.} \textbf{34} (1981), 525--598.
\dref{10.1002/cpa.3160340406}.

\bibitem{HW}
J. He and Y. Wang,
On the universal local and global properties of positive solutions to $\Delta_p
v+b|\nabla v|^q+cv^r=0$ on complete Riemannian manifolds,
\emph{Calc. Var. Partial Differential Equations} \textbf{65} (2026), Paper No.~204.
\dref{10.1007/s00526-026-03377-3}.

\bibitem{Huang}
Y. Huang,
Explicit Barenblatt profiles for fractional porous medium equations,
\emph{Bull. Lond. Math. Soc.} \textbf{46} (2014), 857--869.
\dref{10.1112/blms/bdu045}.


\bibitem{YYL}
Y. Y. Li,
Remark on some conformally invariant integral equations: the method of moving spheres,
\emph{J. Eur. Math. Soc.} \textbf{6} (2004), 153--180.
\dref{10.4171/JEMS/6}.

\bibitem{LZ}
W. Liang and Z. Zhang,
Gradient estimates and Liouville-type theorems for the semilinear elliptic
equation involving the nonlinear gradient source,
preprint (2026). \preprint{2609.13738}.

\bibitem{Lieb}
E. H. Lieb,
Sharp constants in the Hardy--Littlewood--Sobolev and related inequalities,
\emph{Ann. of Math. (2)} \textbf{118} (1983), 349--374.
\dref{10.2307/2007032}.

\bibitem{LSm}
D. Liu and S. Shi,
Liouville theorems for the fractional $m$-Laplacian with product gradient terms, preprint (2026). \preprint{2612.33369}.

\bibitem{MWZ}
X.-N. Ma, W. Wu, and Q. Zhang,
Liouville theorem for elliptic equations involving the sum of the function and its
gradient in $\mathbb R^n$,
preprint (2023, revised 2024). \preprint{2311.04641}.

\bibitem{PQS}
P. Pol\'a\v{c}ik, P. Quittner, and P. Souplet,
Singularity and decay estimates in superlinear problems via Liouville-type
theorems, I: Elliptic equations and systems,
\emph{Duke Math. J.} \textbf{139} (2007), 555--579.
\dref{10.1215/S0012-7094-07-13935-8}.

\bibitem{RS}
X. Ros-Oton and J. Serra,
The Dirichlet problem for the fractional Laplacian: regularity up to the boundary,
\emph{J. Math. Pures Appl. (9)} \textbf{101} (2014), 275--302.
\dref{10.1016/j.matpur.2013.06.003}.

\bibitem{WX}
Z. Wang and J. Xie,
A Liouville theorem for the subcritical Lane--Emden equation with the fractional $p$-Laplacian,
preprint (2026). \preprint{2612.19813}.

\bibitem{ZCCY}
R. Zhuo, W. Chen, X. Cui, and Z. Yuan,
A Liouville theorem for the fractional Laplacian,
preprint (2014). \preprint{1401.7402}.
\end{thebibliography}
\end{document}